\documentclass [11pt] {article}
\usepackage[T1]{fontenc}
\usepackage{lmodern} 
\usepackage{textcomp}
\usepackage{amsmath}
\usepackage{amsfonts}
\usepackage{amsthm}
\usepackage{amssymb}
\usepackage{graphicx}
\usepackage{multicol}
\usepackage{color}
\usepackage{wrapfig}
\usepackage{subfig}
\usepackage[mathscr]{euscript}
\usepackage[all]{xy}
\usepackage{comment}
\usepackage{enumerate}
\usepackage{manfnt} 
\usepackage{array}
\usepackage{tikz-cd}
\usepackage[hidelinks]{hyperref}
\usepackage{cleveref}
\usepackage{aliascnt}
\usepackage{float}
\usepackage{caption}
\usepackage{microtype}
\usepackage{tabularx}
\usepackage{eso-pic}
\usetikzlibrary{fit, backgrounds}
\usetikzlibrary{calc}
\usetikzlibrary{decorations.markings} 
\usetikzlibrary{arrows.meta}           

\DeclareUnicodeCharacter{221E}{\ensuremath{\infty}}

\newtheoremstyle{nonitalic}
  {3pt}        
  {3pt}        
  {}           
  {}           
  {\bfseries}  
  {.}          
  {.5em}       
  {}           

\theoremstyle{plain}

\newtheorem{theorem}{Theorem}[section]
\crefname{theorem}{Theorem}{Theorems}
\Crefname{theorem}{Theorem}{Theorems}

\crefname{mainthm}{Theorem}{Theorems}
\Crefname{mainthm}{Theorem}{Theorems}

\newaliascnt{proposition}{theorem}
\newtheorem{proposition}[proposition]{Proposition}
\aliascntresetthe{proposition}
\crefname{proposition}{Proposition}{Propositions}
\Crefname{proposition}{Proposition}{Propositions}

\newaliascnt{corollary}{theorem}
\newtheorem{corollary}[corollary]{Corollary}
\aliascntresetthe{corollary}
\crefname{corollary}{Corollary}{Corollaries}
\Crefname{corollary}{Corollary}{Corollaries}

\newaliascnt{lemma}{theorem}
\newtheorem{lemma}[lemma]{Lemma}
\aliascntresetthe{lemma}
\crefname{lemma}{Lemma}{Lemmas}
\Crefname{lemma}{Lemma}{Lemmas}

\newaliascnt{conjecture}{theorem}

\aliascntresetthe{conjecture}
\crefname{conjecture}{Conjecture}{Conjectures}
\Crefname{conjecture}{Conjecture}{Conjectures}

\theoremstyle{nonitalic}

\newaliascnt{definition}{theorem}
\newtheorem{definition}[definition]{Definition}
\aliascntresetthe{definition}
\crefname{definition}{Definition}{Definitions}
\Crefname{definition}{Definition}{Definitions}

\newaliascnt{example}{theorem}

\aliascntresetthe{example}
\crefname{example}{Example}{Examples}
\Crefname{example}{Example}{Examples}

\newaliascnt{rem}{theorem}
\newtheorem{rem}[rem]{Remark}
\aliascntresetthe{rem}
\crefname{rem}{Remark}{Remarks}
\Crefname{rem}{Remark}{Remarks}

\newtheorem*{rem*}{Remark}

\newcommand{\R}{\mathbb{R}}

\newcommand{\Q}{\mathbb{Q}}

\newcommand{\cU}{\mathcal{U}}

\newcommand{\im}{\operatorname{im}}
\newcommand{\Id}{\mathrm{Id}}

\newcommand{\lf}{\left}
\newcommand{\ri}{\right}
\newcommand{\norm}[1]{\left\vert{#1}\right\vert} 
\newcommand{\Norm}[1]{\left\Vert{#1}\right\Vert} 
\newcommand{\Map}{\operatorname{Map}}
\newcommand{\Emb}{\operatorname{Emb}}
\newcommand{\bEmb}{\overline{\operatorname{Emb}}}
\newcommand{\Imm}{\operatorname{Imm}}
\newcommand{\Bun}{\operatorname{Bun}}
\newcommand{\Gl}{\operatorname{GL}}

\newcommand{\Psh}{\operatorname{PSh}}

\newcommand{\Disk}{\operatorname{Disk}}
\newcommand{\Man}{\operatorname{Mfld}}
\newcommand{\Top}{\operatorname{Top}}

\newcommand{\Fr}{\operatorname{Fr}}
\newcommand{\ev}{\operatorname{ev}_0}

\newcommand{\Tot}{\operatorname{Tot}}

\newcommand{\Conf}{\operatorname{Conf}}

\newcommand{\cst}{\operatorname{cst}}

\newcommand{\hocolim}[2]{\mathop{\operatorname{hocolim}}\limits_{#1} #2}
\newcommand{\holim}[2]{\mathop{\operatorname{holim}}\limits_{#1} #2}
\newcommand{\hofib}{\operatorname{hofib}}

\newcommand{\us}[1]{\underline{#1}}

\tikzset{
  midarrow/.style={
    postaction={decorate},
    decoration={
      markings,
      mark=at position 0.5 with {\arrow{>}}
    }
  }
}

\makeatother

\begin{document}

\title{Bousfield-Kan spectral sequences for spaces of embeddings in Euclidean spaces}
\date{2026}

\author{Rodrigue Haya Enriquez}

\maketitle

\begin{abstract}
Let $M$ be a closed framed manifold of dimension $d$. For $D>d+2$, we study the rational cohomology of the space of embeddings modulo immersion $\bEmb(M,\R^D)$. This is done using a cosimplicial space $\Omega$ whose totalization is weakly homotopy equivalent to $\bEmb(M,\R^D)$. We describe explicitly the first page of its Bousfield-Kan spectral sequence and show that it converges when $D>2d+1$. In addition, we adapt this spectral sequence for the usual space of embeddings $\Emb(M,\R^D)$.
\end{abstract}

\begingroup
\small
\setlength{\parskip}{2pt}
\linespread{0.9}\selectfont
\tableofcontents
\endgroup

\section{Introduction}

Initiated in \cite{weiss} and \cite{goodwillie}, manifold calculus associates to a space-valued presheaf $F$ on manifolds a Taylor tower
\[
F\rightarrow T_{\infty}F \rightarrow \cdots\rightarrow T_{2}F \rightarrow T_{1}F
\]
where each term is determined by the values of $F$ on finite
disjoint unions of Euclidean balls. Remarkably, for the embedding presheaf $M\mapsto\Emb(M,W)$, Goodwillie and Klein have proved that the map
\[
\Emb(M,W)\rightarrow T_{\infty}\Emb(M,W)
\]
is a weak homotopy equivalence when $\dim W>\dim M+2$. 

Using this result, Sinha constructed in \cite{sinha} and \cite{sinha_bis} cosimplicial models for spaces of long knots. To stress the relevance of these models, he shows that the associated Bousfield-Kan spectral sequences converge rationally. As a follow-up, in \cite{rational}, Lambrechts, Tourtchine and Voli{\'c} have exploited the model developed in \cite{sinha} to fully compute the rational homology of spaces of long knots in dimension at least $4$. 

Recently, Boavida de Brito, Lambrechts, Pryor and Songhafouo Tsopméné have constructed a similar cosimplicial model to compute $T_\infty F(M)$ for a closed $d$-dimensional manifold $M$ and an arbitrary space-valued presheaf $F$ on manifolds.

Their construction requires as inputs a finite simplicial set $X$ and a homeomorphism $\norm{X}\cong M$. Applying their construction to the presheaf $\Emb(-,\R^D)$ and combining with the excision estimate, this yields a Reedy fibrant cosimplicial space $\Omega$ satisfying

\begin{enumerate}
\item $\Tot(\Omega)\simeq\Emb(M,\R^D)$,
\item for each cosimplicial map $\theta:[p]\rightarrow [q]$, there is a framed embedding $\iota_\theta:X_q\times\R^d\hookrightarrow X_p\times\R^d$ such that $\pi_0(\iota_\theta)\cong (X_\theta:X_q\rightarrow X_p)$ and a weak homotopy equivalence of maps 
\[(\Omega^\theta:\Omega^p\rightarrow\Omega^q)\simeq (\iota_\theta^*:\Emb(X_p\times\R^d,\R^D)\rightarrow\Emb(X_q\times\R^d,\R^D)). 
\] 
\end{enumerate}

We also refer to \cite{main_haya} for an alternative proof of the existence of such a cosimplicial space and how to extend the result to manifolds with tangential structures (in particular manifolds with a framing).

Likewise, we can set up a cosimplicial model $\bar{\Omega}$ for the space of embeddings \emph{modulo immersion} $\bEmb(M,\R^D)$, defined as the homotopy fiber of the inclusion $\Emb(M,\R^D)\hookrightarrow\Imm(M,\R^D)$ into the space of immersions. 

In the spirit of the previous models, our main goal is to study the Bousfield-Kan spectral sequence associated to $\Omega$ and $\bar{\Omega}$ to compute $H^*(\Emb(M,\R^D),\Q)$ and $H^*(\bEmb(M,\R^D),\Q)$ respectively. Crucially, we use the weak homotopy equivalences

\begin{align*}
(\Omega^\theta:\Omega^p\rightarrow\Omega^q)\simeq \lf(\iota_\theta^*:\Emb(X_p\times\R^d,\R^D)\rightarrow\Emb(X_q\times\R^d,\R^D)\ri), \\
(\bar{\Omega}^\theta:\bar{\Omega}^p\rightarrow\bar{\Omega}^q)\simeq \lf(\iota_\theta^*:\bEmb(X_p\times\R^d,\R^D)\rightarrow\bEmb(X_q\times\R^d,\R^D)\ri)
\end{align*}

where $\iota_\theta:X_q\times\R^d\hookrightarrow X_p\times\R^d$ is a framed embedding such that $\pi_0(\iota_\theta)\cong (X_\theta:X_q\rightarrow X_p)$. In addition, we use the homotopy equivalences
\begin{align*}
\Emb(X_p\times\R^d,\R^D)&\simeq\Conf(X_p,\R^D)\times\Imm(X_p\times\R^d,\R^D), \\
\bEmb(X_p\times\R^d,\R^D)&\simeq\Conf(X_p,\R^D).
\end{align*}

For a finite set $S$, the rational cohomology rings of the configuration space $\Conf(V,\R^D)$ and the space of immersions $\Imm(S\times\R^d,\R^D)$ are well known. The former has been computed by Cohen (\cite{cohen}) and is isomorphic to the commutative graded algebra
\[
\mathcal{G}(S,D):=\frac{\operatorname{Sym}(\omega_{ij})_{i,j\in S}}{(\omega_{ii},\omega^2_{ij},\omega_{ij}-(-1)^{D}\omega_{ji},\omega_{ij}\omega_{jl}+\omega_{jl}\omega_{li}+\omega_{li}\omega_{ij})}.
\]

Moreover, using the Smale-Hirsch theorem (\cite{hirsch}), we will show that the space $\Imm(S\times\R^d,\R^D)$ is homotopy equivalent to $V_d(D)^S$ where $V_d(D)$ is the Stiefel manifold of $d$-frames in $\R^D$ whose rational cohomology is also known (\cite[Theorem 3.14]{mimura}). Using these explicit descriptions of the homotopy types of $\Omega^p,\bar{\Omega}^p$, we will prove the following results.

\begin{theorem}\label{main_SS}
Let $M$ be a closed parallelizable manifold of dimension $d$, $X$ a finite simplicial set whose geometric realization is homeomorphic to $M$ and $D>2d+1$. Then there exists a second quadrant spectral sequence $\{(E^{-p,q}_r,\partial_r)_{p,q\geq 0}\}_{r\geq 0}$ converging to $H^*(\bEmb(M,\R^D),\Q)$ whose first page is given by

\[
E^{-p,\ast}_1\cong\lf(\mathcal{G}(X_p,D),\partial_1\ri)
\]
where $\partial_1:E^{-p,\ast}_1\rightarrow E^{-p+1,\ast}_1$ is defined on generators by

\[
\partial_1(\omega_{uv})=\displaystyle\sum\limits_{i=0}^{p}(-1)^i\omega_{d_i(u)d_i(v)}.
\]
\end{theorem}

\begin{theorem}\label{main_SS_bis}
Let $M$ be a closed parallelizable manifold of dimension $d$, $X$ a finite simplicial set whose geometric realization is homeomorphic to $M$ and $D>2d+1$. Then there exists a second quadrant spectral sequence $\{(E^{-p,q}_r,\partial_r)_{p,q\geq 0}\}_{r\geq 0}$ converging to $H^*(\Emb(M,\R^D),\Q)$ whose first page is given by:
\begin{enumerate}
\item $E^{-p,\ast}_1\cong \mathcal{G}(X_p,D)\otimes H^*(V_d(D))^{\otimes X_p}$,
\item the differential $\partial_1:E^{-p,\ast}_1\rightarrow E^{-(p-1),\ast}_1$ is defined by $\partial_1=\sum_{i=0}^p (-1)^i d_i$ where 
\[
d_i:H^*(\Omega^p)\rightarrow H^*(\Omega^{p-1})
\]
is induced from a framed embedding $X_p\times\R^d\hookrightarrow X_{p-1}\times\R^d$ over the face map $d_i:X_p\rightarrow X_{p-1}$, as in \Cref{map_cohomology_bis}.
\end{enumerate}
\end{theorem}

Before studying the cosimplicial spaces and their Bousfield-Kan spectral sequences, we recall \emph{manifold calculus} from the enriched viewpoint developed in \cite{manifold}. In this framework, we consider the topological category $\Man_d$ consisting of $d$-dimensional smooth manifolds and embeddings between them. Contravariant functors on manifolds are then formally defined as enriched functors $F:\Man^{op}_d\rightarrow\Top$. While the presheaf of embeddings $\Emb(-,\R^D):\Man^{op}_d\rightarrow\Top$ makes sense in this framework, it is not clear how to turn $\bEmb(-,\R^D)$ into a presheaf. Indeed, since it is defined as a homotopy fiber, it requires a basepoint and it is not clear how to make the choice of this basepoint functorial. To overcome this problem, we restrict to the topological category $\Man^{fr}_d$ of \emph{framed} manifolds. In \Cref{section_framed_manifolds}, we recall the definitions of this category and the $T_\infty$ approximation for presheaves $F:\lf(\Man^{fr}_d\ri)^{op}\rightarrow\Top$ and some properties. Once this is done, we define in \Cref{section_framed_model} the presheaf $\bEmb(-,\R^D):\lf(\Man^{fr}_d\ri)^{op}\rightarrow\Top$. This will not be done using the usual homotopy fiber definition, but this will be homotopy equivalent.

Having the presheaf $\bEmb(-,\R^D):\lf(\Man^{fr}_d\ri)^{op}\rightarrow\Top$, we may apply the result of \cite{model} (see also \cite[Section 9.1]{main_haya} for an alternative proof and more details about the case framed manifolds) to obtain the cosimplicial model $\bar{\Omega}$. We start with this model since the homotopy types of the spaces $\bar{\Omega}^p$ are simpler than those of $\Omega^p$. We then prove \Cref{main_SS} using similar methods to \cite[Section 7]{sinha}. 

Next we address the cosimplicial space $\Omega$. Part of the arguments done for $\bar{\Omega}$ will be reused and we prove \Cref{main_SS_bis} similarly. 

\subsection*{Acknowledgements}
This work is part of the author's PhD thesis. 

The author thanks his thesis advisors, Pascal Lambrechts and Nathalie Wahl, for their careful reading and for providing helpful comments. He also thanks Gregory Arone for pointing out a mistake in an earlier proof of \Cref{zero_normalized_bis}.

The author was supported by the "Fonds de la Recherche Scientifique–FNRS" under the Aspirant Fellowship FC 49827. 

\subsection*{Use of generative AI}
Most of this work has been written in 2025 and at the beginning of 2026. During this period, generative AI has been used to assist with \LaTeX  and the code used for the computations in \Cref{computations}. Recently, it has also been used for reviewing the writing (syntax, typos...) and reworking the code to make it cleaner and more robust.

\section{Manifold calculus for framed manifolds}\label{section_framed_manifolds}
This section is meant as a recollection of fairly standard results.

Let $\Man_d$ be the topological category whose objects are smooth $d$-dimensional manifolds without boundary and for such manifolds $M,N$, the mapping space is the space of embeddings $\Emb(M,N)$ endowed with the weak $C^\infty$-topology. Let $\Top$ be the topological category of CGWH spaces. Following \cite{manifold}, \emph{manifold calculus} studies (enriched) presheaves $F:\Man_d^{op}\rightarrow\Top$ through a sequence of approximations
\[
F\Rightarrow T_\infty F\Rightarrow\cdots\Rightarrow T_2F\Rightarrow T_1F.
\]

The goal of this section is to adapt this construction for \emph{framed} manifolds and framed embeddings between them.

Following \cite[V,5-14]{andrade}, we recall the construction of the space of \emph{framed} embeddings $\Emb^{fr}(M,N)$ between framed manifolds without boundary and the topological category $\Man^{fr}_d$ of framed $d$-dimensional smooth manifolds without boundary. 

Next, for a presheaf $F:\lf(\Man^{fr}_d\ri)^{op}\rightarrow\Top$, we define its Taylor approximation $T_\infty^{fr} F:(\Man^{fr}_d)^{op}\rightarrow\Top$ and explain how it relates to the Taylor approximation defined in the non framed case. 

\subsection{The topological category of framed manifolds}
We first review the topological category of framed manifolds following \cite[V.10]{andrade}. 

Given a smooth $d$-dimensional manifold $M$ without boundary, we write $\Fr_M$ its frame bundle. A \emph{framing} on $M$ is the datum of an isomorphism of principal $\Gl(d)$-bundles

\[
\begin{tikzcd}
M\times\Gl(d)\arrow[rr,"\psi_M","\cong"']\arrow[dr] & & \Fr_M\arrow[dl] \\
& M &
\end{tikzcd}.
\]

We refer to manifolds endowed with a framing as \emph{framed manifolds}. For two $\Gl(d)$-principal bundles $E\rightarrow M,F\rightarrow N$, we write $\Map^{\Gl(d)}(E,F)$ for the space of bundle maps $\Gl(d)$-equivariant on fibers.

Given framed manifolds $M$ and $N$, we get a map $\psi_{M,N}:\Map(M,N)\rightarrow \Map^{\Gl(d)}(\Fr_M,\Fr_N)$ given by the composition
\begin{align*}
\Map(M,N) & \xrightarrow{-\times\Gl(d)}\Map^{\Gl(d)}(M\times\Gl(d),N\times\Gl(d)) \\
& \xrightarrow{(\psi_M^{-1},\psi_N)}\Map^{\Gl(d)}(\Fr_M,\Fr_N)
\end{align*}

We have a forgetful map $L:\Emb(M,N)\rightarrow\Map(M,N)$ and a projection map 
\[
\pi:\Map^{\Gl(d)}(M\times\Gl(d),N\times\Gl(d))\rightarrow\Map(M,N).
\]

Moreover, we write $D:\Emb(M,N)\rightarrow\Map^{\Gl(d)}(\Fr_M,\Fr_N)$ for the derivative map.

\begin{definition}
Given framed manifolds $M$ and $N$, the space of \emph{framed embeddings} $\Emb^{fr}(M,N)$ is the space of pairs $(\eta,\gamma)$ where $\eta\in\Emb(M,N)$ and $\gamma:[0,1]\rightarrow\Map^{\Gl(d)}(\Fr_M,\Fr_N)$ is a homotopy such that 
\begin{enumerate}
\item $\gamma(0)=D\eta$.
\item $\gamma(1)=\psi_{M,N}(L(\eta))$.
\item $\pi(\gamma(t))=L(\eta)$ for all $t\in [0,1]$.
\end{enumerate}
\end{definition}

\begin{rem}
The notation $\Emb^{fr}(M,N)$ is slightly abusive since it depends on the framings $\psi_M,\psi_N$. However, this will not cause confusion.
\end{rem}

\begin{definition}
The topological category $\Man^{fr}_d$ of framed manifolds has
\begin{enumerate}
\item Objects: $d$-dimensional framed manifolds without boundary.
\item For two objects $M,N$, their mapping space is $\Emb^{fr}(M,N)$.
\item Composition is induced by the maps 
\begin{align*}
& \Emb^{fr}(M,N)\times\Emb^{fr}(N,P)\rightarrow\Emb^{fr}(M,P), \\
& ((\eta,\gamma),(\eta',\gamma'))\mapsto(\eta'\circ\eta,\gamma'\circ\gamma)
\end{align*}
 where $\gamma'\circ\gamma$ is the vertical composition $(\gamma'\circ\gamma)(t)=\gamma'(t)\circ\gamma(t)$.
\item Identities are $(\Id_M:M=M)\in\Emb^{fr}(M,M)$. 
\end{enumerate}
\end{definition}

The forgetful map $L:\Emb^{fr}(M,N)\rightarrow\Emb(M,N)$ extends to an enriched functor $L:\Man^{fr}_d\rightarrow\Man_d$. Moreover, unwinding the definition of $\Emb^{fr}(M,N)$ we also get the following description.
\begin{proposition}
The space $\Emb^{fr}(M,N)$ is homotopy equivalent to the homotopy pullback of the span
\[
\begin{tikzcd}
& \Map(M,N)\arrow[d,"\psi_{M,N}"] \\
\Emb(M,N)\arrow[r,"D"'] & \Map^{Gl(d)}(\Fr_M,\Fr_N)
\end{tikzcd}.
\]
\end{proposition}

\ \

\ \

Now fix a framing $\psi_{\R^d}:\R^d\times\Gl(d)\cong\Fr_{\R^d}$ on the Euclidean ball $\R^d$. Notice that for $n\geq 0$, defining $\us{n}:=\{1,\cdots,n\}$, this framing gives a framing $\us{n}\times\psi_{\R^d}: (\us{n}\times\R^d)\times\Gl(d)\cong\Fr_{\us{n}\times\R^d}$ on the disjoint union $\us{n}\times\R^d$.

\begin{definition}
We define $\Disk^{fr}_d$ to be the full subcategory of $\Man^{fr}_d$ where objects are framed manifolds of the form $(\us{n}\times\R^d,\us{n}\times\psi_{\R^d})$ for some $n\geq 0$.
\end{definition}

We now recall a useful connection to configuration spaces. For a framed manifold $M$, let $D_0:\Emb(\us{n}\times\R^d,M)\rightarrow\Fr_{\Conf(n,M)}$ the map defined by taking derivatives at the origins and let $\ev:\Emb^{fr}(\us{n}\times\R^d,M)\rightarrow\Conf(n,M)$ be the map evaluating embedded disks at the origins. These maps fit into a commutative square

\[
\begin{tikzcd}
\Emb(\us{n}\times\R^d,M)\arrow[r,"D_0"] & \Fr_{\Conf(n,M)}\arrow[d] \\
\Emb^{fr}(\us{n}\times\R^d,M)\arrow[u]\arrow[r,"\ev"'] & \Conf(n,M))
\end{tikzcd}.
\]

\begin{proposition}\label{disk_as_conf}\cite[V,14.4]{andrade}
The maps
\begin{align*}
D_0:\Emb(\us{n}\times\R^d,M)\rightarrow\Fr_{\Conf(n,M)},\\
\ev:\Emb^{fr}(\us{n}\times\R^d,M)\rightarrow\Conf(n,M)
\end{align*}
are homotopy equivalences and Hurewicz fibrations.
\end{proposition}

\subsection{Manifold calculus for framed manifolds}
The topological category $\Man_d$ admits a full subcategory $\Disk_d\subset\Man_d$ whose objects are finite disjoint unions of Euclidean balls $\R^d$. Moreover, for a manifold $M\in\Man_d$, we get a presheaf $\Emb(-,M):\Disk_d^{op}\rightarrow\Top,U\mapsto\Emb(U,M)$.

Now let $F:\Man_d^{op}\rightarrow\Top$ be a presheaf. It restricts to another presheaf $F_{|\Disk_d}:\Disk_d^{op}\rightarrow\Top$. Let $\Psh(\Disk_d)$ be the topological category of presheaves $F:\Disk_d^{op}\rightarrow\Top$ and spaces of natural transformations between them. It is endowed with the projective model structure where weak equivalences are objectwise weak homotopy equivalences.

Following \cite[Definition 4.2]{manifold}, the presheaf $T_\infty F:\Man_d^{op}\rightarrow\Top$ is defined for $M\in\Man_d$ by the (derived) space of natural transformations
\[
T_\infty F(M):=\R\Map_{\Psh(\Disk_d)}(\Emb(-,M),F_{|\Disk_d}).
\]

This suggests the following definition.

\begin{definition}
Let $F:\lf(\Man_d^{fr}\ri)^{op}\rightarrow\Top$ be a presheaf. The presheaf $T_\infty^{fr}F:\lf(\Man_d^{fr}\ri)^{op}\rightarrow\Top$ is defined for $M\in\Man^{fr}_d$ by
\[
T_\infty^{fr}F(M):=\R\Map_{\Psh\lf(\Disk^{fr}_d\ri)}(\Emb^{fr}(-,M),F_{|\Disk^{fr}_d})
\]
where $\Psh(\Disk^{fr}_d)$ is the topological category of presheaves $F:\lf(\Disk_d^{fr}\ri)^{op}\rightarrow\Top$. 
\end{definition}

Similarly to the non framed case, for a presheaf $F:\lf(\Man_d^{fr}\ri)^{op}\rightarrow\Top$, there is a natural transformation $F\Rightarrow T_\infty^{fr} F$. Moreover, the assignment $F\mapsto T^{fr}_\infty$ defines a functor 
\[
T_{\infty}^{fr}:\Psh\lf(\Man^{fr}_d\ri)\rightarrow\Psh\lf(\Man^{fr}_d\ri).
\]

\begin{lemma}\label{holim_T_inf}
The functor $T_{\infty}^{fr}:\Psh\lf(\Man^{fr}_d\ri)\rightarrow\Psh\lf(\Man^{fr}_d\ri)$ preserves homotopy limits.
\end{lemma}

\begin{proof}
Let $F_{-}:I\rightarrow\Psh\lf(\Man^{fr}_d\ri)$ be a diagram and $M\in\Man^{fr}_d$. Because homotopy limits commute with derived mapping spaces, we have a chain of weak homotopy equivalences:
\begin{align*}
T_{\infty}^{fr}\lf(\holim{u\in I}{F_u}\ri)(M) &=\R\Map_{\Psh\lf(\Disk^{fr}_d\ri)}\lf(\Emb^{fr}(-,M),\holim{u\in I}{F_u}\ri) \\
&\simeq\holim{u\in I}{\R\Map_{\Psh\lf(\Disk^{fr}_d\ri)}(\Emb^{fr}(-,M),F_u)} \\
&=\holim{u\in I}{T_\infty^{fr}F_u(M)}.
\end{align*}
Since homotopy limits of presheaves are computed pointwise, the result follows.

\end{proof}

Now consider a presheaf $F:\Man_d^{op}\rightarrow\Top$. The two examples of interest are the presheaves $\Emb(-,\R^D),\Imm(-,\R^D)$ consisting respectively of the spaces of embeddings and immersions into $\R^D$. The forgetful functor $L:\Man_d^{fr}\rightarrow\Man_d$ induces another presheaf $L^*F:\lf(\Man_d^{fr}\ri)^{op}\rightarrow\Top$. 

Consider a natural transformation $\eta:\Emb(-,M)\Rightarrow F$ in $\Psh(\Disk_d)$. This restricts to a natural transformation $L^*\eta:L^*\Emb(-,M)\Rightarrow L^*F$ in $\Psh\lf(\Disk^{fr}_d\ri)$. Because of the natural transformation $\Emb^{fr}(-,M)\Rightarrow\Emb(-,M)$ this gives a natural transformation $\eta^{fr}:\Emb^{fr}(-,M)\Rightarrow L^*F$. This defines a map 
\begin{align*}
& \R\Map_{\Psh(\Disk_d)}(\Emb(-,M),F) \\
& \rightarrow\R\Map_{\Psh\lf(\Disk_d^{fr}\ri)}(\Emb^{fr}(-,M),L^*F),
\end{align*}
that is, a map $\varphi:L^*T_\infty F(M)\rightarrow T^{fr}_\infty L^*F(M)$.

\begin{proposition}\label{same_T_inf}
Let $F:\Man_d^{op}\rightarrow\Top$ be a presheaf and $M$ be a framed manifold. Then the map
\[
\varphi_M: L^*T_\infty F(M)\xrightarrow{\simeq} T^{fr}_\infty L^*F(M)
\]
is a weak homotopy equivalence.
\end{proposition}

The proof of \Cref{same_T_inf} goes by reducing the equivalence to the case where $M\in\Disk^{fr}_d$.

\begin{definition}
Let $M$ be a manifold. A \emph{complete Weiss cover} of $M$ is a poset $\mathcal{U}$ of open subsets of $M$ ordered by inclusions such that:
\begin{enumerate}
\item Each element $U\in\mathcal{U}$ is diffeomorphic to a finite disjoint union of Euclidean balls.
\item Any finite subset $S\subset M$ is contained in at least one element $U\in\mathcal{U}$.
\item For such a finite subset and elements $U,V\in\mathcal{U}$, if $S\subset U\cap V$, then there exists $W\in\mathcal{U}$ such that $S\subset W\subset U\cap V$. 
\end{enumerate}
\end{definition}

\begin{rem}
By \cite[Proposition 2.10]{manifold}, each manifold $M$ admits a complete Weiss cover. Moreover, using an inductive argument, the third condition is equivalent to the following condition: for a finite subset $S$ and elements $U_{i_1},\cdots,U_{i_n}\in\cU$ for some $n\geq 0$, there exists $W\in\mathcal{U}$ such that
\[
S\subset W\subset\bigcap\limits_{k=1,\cdots,n}U_{i_k}.
\]
\end{rem}

For a framed manifold $M$, each open subset $U\subset M$ inherits the framing so that the presheaf $\Emb^{fr}(-,U):\lf(\Disk^{fr}_d\ri)^{op}\rightarrow\Top$ is well defined.

\begin{lemma}\label{hocolim_presheaves}
Let $M$ be a framed manifold and $\mathcal{U}$ a complete Weiss cover of $M$. Then there is a weak equivalence in $\Psh\lf(\Disk_d^{fr}\ri)$:
\[
\hocolim{U\in\mathcal{U}}{\Emb^{fr}(-,U)}\xrightarrow{\simeq} \Emb^{fr}(-,M).
\]
\end{lemma}

To prove this, we first need the following result.

\begin{theorem}\label{van_kampen}\cite[Corollary 1.6]{dugger}
Let $M$ be a topological space and $\mathcal{U}$ an open cover. Assume that any finite intersection of open subsets in $\mathcal{U}$ is covered by other subsets in $\mathcal{U}$. Then there is a weak homotopy equivalence 
\[
\hocolim{U\in\mathcal{U}}{U}\xrightarrow{\simeq} M.
\]
\end{theorem}

\begin{lemma}\label{weiss_is_van_kampen}
Let $M$ be a manifold and $\cU$ be a complete Weiss cover of $M$. For any $n\geq 0$, the set $\cU_n:=\{\Conf(n,U)\subset \Conf(n,M),U\in\cU\}$ forms an open cover of $\Conf(n,M)$. Moreover, any finite intersection of open subsets of $\cU_n$ is covered by other subsets of $\cU_n$.
\end{lemma}

\begin{proof}
For each $U\in\cU$, the subset $\Conf(n,U)\subset \Conf(n,M)$ is open. Furthermore, consider $c\in\Conf(n,M)$.  Since $\cU$ is a complete Weiss cover, there exists an open subset $U\in\cU$ such that $U$ contains the points of $c$. In other words, $c\in U^n$ which implies $c\in\Conf(n,U)$. Now let $m\geq 0$, $U_{i_1},\cdots,U_{i_m}\in\cU$ and assume that the intersection $\Conf(n,U_{i_1})\cap\cdots\cap\Conf(n,U_{i_m})$ is not covered by subsets of $\cU_n$. Then there exists $c\in \Conf(n,U_{i_1})\cap\cdots\cap\Conf(n,U_{i_m})$ such that there is no element $W\in\cU$ for which 
\[
c\in \Conf(n,W)\subset\bigcap\limits_{k=1,\cdots,m}\Conf(n,U_{i_k}).
\]
This contradicts the fact that $\cU$ is a complete Weiss cover.
\end{proof}

\begin{proof}[Proof of \Cref{hocolim_presheaves}]
It is enough to prove that we have objectwise weak homotopy equivalences. Fix an object $D\cong\underline{n}\times\R^d$ and consider the following square: 

\[
\begin{tikzcd}
\hocolim{U\in\mathcal{U}}{\Emb^{fr}(D,U)}\arrow[r,"\ev"]\arrow[d]& \hocolim{U\in\mathcal{U}}{\Conf(n,U)}\arrow[d] \\
\Emb^{fr}(D,M)\arrow[r,"\ev"'] & \Conf(n,M)
\end{tikzcd}.
\]

By \Cref{disk_as_conf}, the maps 
\begin{align*}
& \ev:\hocolim{U\in\mathcal{U}}{\Emb^{fr}(D,U)}\rightarrow\hocolim{U\in\mathcal{U}}{\Conf(n,U)},\\
& \ev:\Emb^{fr}(D,M)\rightarrow\Conf(n,M)
\end{align*}
 are weak homotopy equivalences. By \Cref{weiss_is_van_kampen} and \Cref{van_kampen}, so is the map 
\[
\hocolim{U\in\mathcal{U}}{\Conf(n,U)}\rightarrow\Conf(n,M).
\]
We deduce that the map 
\[
\hocolim{U\in\mathcal{U}}{\Emb^{fr}(D,U)}\rightarrow\Emb^{fr}(D,M)
\]
is also a weak homotopy equivalence.

\end{proof}

\begin{proof}[\Cref{same_T_inf}]
By definition of $T_\infty F,T_\infty^{fr} F$, it is enough to prove the weak homotopy equivalence

\begin{align*}
& \R\Map_{\Psh(\Disk_d^{fr})}(\Emb^{fr}(-,M),L^*F) \\
& \simeq\R\Map_{\Psh(\Disk_d)}(\Emb(-,M),F).
\end{align*}

This comes from the following chain of weak homotopy equivalences:
\begin{align*}
& \R\Map_{\Psh(\Disk_d^{fr})}(\Emb^{fr}(-,M),L^*F) \\
& \simeq \R\Map_{\Psh(\Disk_d)^{fr}}(\hocolim{D\in\mathcal{U}}{\Emb^{fr}(-,U)},L^*F) &\text{ (\Cref{hocolim_presheaves})} \\
& \simeq \holim{U\in\mathcal{U}}{\R\Map_{\Psh(\Disk_d^{fr})}(\Emb^{fr}(-,U),L^*F)} \\
& \simeq \holim{U\in\mathcal{U}}{L^*F(U)} & \text{ (Yoneda lemma)} \\
& \simeq \holim{U\in\mathcal{U}}{F(U)} \\
& \simeq \holim{U\in\mathcal{U}}{\R\Map_{\Psh(\Disk_d)}(\Emb(-,U),F)} & \text{ (Yoneda lemma)} \\
& \simeq \R\Map_{\Psh(\Disk_d)}(\hocolim{U\in\mathcal{U}}{\Emb(-,U)},F) \\
& \simeq \R\Map_{\Psh(\Disk_d)}(\Emb(-,M),F) &\text{ (\Cref{hocolim_presheaves})}.
\end{align*}
\end{proof}

\section{A cosimplicial model of spaces of embeddings modulo immersion}\label{section_framed_model}

Let $D>d+2$ and $M\in\Man_d$. The space $\bEmb(M,\R^D)$ of embeddings modulo immersion is the homotopy fiber 
\[
\hofib_e(\Emb(M,\R^D)\hookrightarrow\Imm(M,\R^D))
\]
over a fixed embedding $e$. Similarly to the cosimplicial model developed by Sinha in \cite{sinha}, we construct a cosimplicial space $\Omega$ such that its totalization is weakly homotopy equivalent to $\bEmb(M,\R^D)$. 

We first fix a functoriality issue. Due to the necessity of fixing a basepoint, it is not clear how to turn the definition based on the homotopy fiber into a functor $\bEmb(-,\R^D):\Man_d^{op}\rightarrow\Top$. To remedy this, we restrict to framed manifolds and define the presheaf $\bEmb(-,\R^D):\Man_d^{op}\rightarrow\Top$ slightly differently.

\subsection{The presheaf of embeddings modulo immersion}

\begin{definition}
Let $M,N$ be smooth manifolds of dimension $d,D$ respectively with $d<D$, and $E\rightarrow M,F\rightarrow N$ vector bundles. The space $\Bun(E,F)$ consists of bundle maps
\[
\begin{tikzcd}
E\arrow[d]\arrow[r,"\bar{f}"] & F\arrow[d] \\
M\arrow[r,"f"'] & N
\end{tikzcd}
\]
for which the linear map $\bar{f}_x:E_x\rightarrow F_{f(x)}$ is a monomorphism for each $x\in M$.
\end{definition}

The Smale-Hirsch theorem states that the derivative map $D:\Imm(M,N)\rightarrow\Bun(TM,TN)$ is a weak homotopy equivalence when $D>d$. Now let $V_d(D)$ be the Stiefel manifold of (not necessarily orthonormal) $d$-frames in $\R^D$. For a framed manifold $M$, its framing provides an isomorphism of vector bundles $\Bun(TM,T\R^D)\xrightarrow{\cong}\Bun(M\times\R^d,T\R^D)$. Fixing a framing on $\R^D$, this in turn provides an isomorphism $\Bun(TM,T\R^D)\xrightarrow{\cong}\Bun(M\times\R^d,\R^D\times\R^D)$. This fits into a composition where the other maps are weak homotopy equivalences:
\begin{align*}
\Imm(M,\R^D)& \xrightarrow{\simeq}\Bun(TM,T\R^D) \\
& \xrightarrow{\cong}\Bun(M\times\R^d,\R^D\times\R^D) \\
& \xrightarrow{\simeq}\Map(M,\R^D)\times\Map(M,V_d(D)) \\
& \xrightarrow{\simeq}\Map(M,V_d(D)).
\end{align*}

In particular, for $n\geq 0$, we have a homotopy equivalence $\Map(\us{n}\times\R^d,V_d(D))\xrightarrow{\simeq} V_d(D)^n$ whence another homotopy equivalence $\Imm(\us{n}\times\R^d,\R^D)\xrightarrow{\simeq} V_d(D)^n$.

Because the framing is part of the datum of an object of $\Man^{fr}_d$, the isomorphism $\Bun(TM,T\R^D)\xrightarrow{\cong}\Bun(M\times\R^d,\R^D\times\R^D)$ is natural in $M\in\Man^{fr}_d$. The other maps are natural as well so that the map $\Imm(M,\R^D)\rightarrow\Map(M,V_d(D))$ is also natural in $M$. This provides a natural map $\Emb(M,\R^D)\rightarrow\Imm(M,\R^D)\rightarrow\Map(M,V_d(D))$.

\begin{definition}
Given an object $M\in\Man^{fr}_d$, we define $\bEmb(M,\R^D)$ to be the homotopy pullback of the span
\[
\begin{tikzcd}
& \ast\arrow[d,"\cst_v"] \\
\Emb(M,\R^D)\arrow[r] & \Map(M,V_d(D))
\end{tikzcd}
\]
where $v\in V_d(D)$ is a fixed frame and $\cst_v:M\rightarrow V_d(D)$ is the constant map $x\mapsto v$.
\end{definition}

As said previously, this span is natural in $M$ so that $\bEmb(M,\R^D)$ extends to a presheaf $\bEmb(-,\R^D):\lf(\Man^{fr}_d\ri)^{op}\rightarrow\Top$. Moreover, there is a natural transformation $\bEmb(-,\R^D)\Rightarrow\Emb(-,\R^D)$.

Because of the weak homotopy equivalence 
\begin{align*}
\Imm(M,\R^D)\simeq\Map(M,V_d(D)),
\end{align*}
we recover up to homotopy the usual definition of embeddings modulo immersions. In particular, for $n\geq 0$, evaluation at the origins gives a composition
\[
\bEmb(\us{n}\times\R^d,\R^D)\rightarrow\Emb(\us{n}\times\R^d,\R^D)\rightarrow \Conf(n,\R^D)
\]
which is a weak homotopy equivalence.

\subsection{The cosimplicial space $\bar{\Omega}$}

Let $M$ be a closed $d$-dimensional framed manifold, $X$ be a finite simplicial set whose geometric realization is homeomorphic to $M$ and $F:\lf(\Man^{fr}_d\ri)^{op}\rightarrow\Top$.

By \cite{model} (see also \cite[Section 9.1]{main_haya} for an alternative proof and more details about the case of framed manifolds), we get a Reedy fibrant cosimplicial space $\bar{\Omega}$ satisfying

\begin{enumerate}
\item $\Tot(\bar{\Omega})\simeq T_\infty^{fr} F(M)$.
\item For each cosimplicial map $\theta:[p]\rightarrow [q]$, there is a framed embedding $\iota_\theta:X_q\times\R^d\hookrightarrow X_p\times\R^d$ such that $\pi_0(\iota_\theta)\cong (X_\theta:X_q\rightarrow X_p)$ and a weak homotopy equivalence of maps 
\[(\bar{\Omega}^\theta:\bar{\Omega}^p\rightarrow\bar{\Omega}^q)\simeq (\iota_\theta^*:T_\infty^{fr} F(X_p\times\R^d)\rightarrow T_\infty^{fr} F(X_q\times\R^d)).
\] 
\end{enumerate}

Naturally, we will apply this construction to the presheaf $F:\bEmb(-,\R^D):\lf(\Man^{fr}_d\ri)^{op}\rightarrow\Top$. 

\begin{proposition}\label{framed_GW}
If $D-d>2$, the natural maps 
\begin{align*}
& \bEmb(M,\R^D)\rightarrow T_\infty^{fr}\bEmb(M,\R^D), \\
& \bEmb(\us{n}\times\R^d,\R^D)\rightarrow T_\infty^{fr}\bEmb(\us{n}\times\R^d,\R^D)
\end{align*}
are weak homotopy equivalences.
\end{proposition}
 
\begin{proof}
Consider the diagram
\[
\begin{tikzcd}
\bEmb(M,\R^D)\arrow[d]\arrow[r] & \Emb(M,\R^D)\arrow[d]\arrow[r] & \Map(M,V_d(D))\arrow[d] \\
T_\infty^{fr}\bEmb(M,\R^D)\arrow[r] & T_\infty^{fr}\Emb(M,\R^D)\arrow[r] & T_\infty^{fr}\Map(M,V_d(D))
\end{tikzcd}.
\]
The top horizontal sequence is a homotopy fiber sequence by definition. By \Cref{holim_T_inf}, so is the bottom horizontal sequence. Hence it is enough to prove that the right and middle vertical maps are weak homotopy equivalences.

The presheaf $\Map(-,V_d(D)):\Man_d^{op}\rightarrow\Top$ is polynomial (\cite[Example 10.2.8]{munson}), therefore the natural map $\Map(M,V_d(D))\rightarrow T_\infty\Map(M,V_d(D))$ is a weak homotopy equivalence. Moreover, the Goodwillie-Klein-Weiss excision estimate asserts that the natural map $\Emb(M,\R^D)\rightarrow T_\infty\Emb(M,\R^D)$ is also a weak homotopy equivalence. Combined with \Cref{same_T_inf}, we deduce that the right and middle vertical maps are weak homotopy equivalences. 

The proof is the same for the second equivalence.

\end{proof} 

By \Cref{framed_GW}, we deduce the existence of a cosimplicial space $\bar{\Omega}$ satisfying 
\begin{enumerate}
\item $\Tot(\bar{\Omega})\simeq\bEmb(M,\R^D)$. 
\item For each cosimplicial map $\theta:[p]\rightarrow [q]$, there is a framed embedding $\iota_\theta:X_q\times\R^d\hookrightarrow X_p\times\R^d$ such that $\pi_0(\iota_\theta)\cong (X_\theta:X_q\rightarrow X_p)$ and a weak homotopy equivalence of maps 
\[(\bar{\Omega}^\theta:\bar{\Omega}^p\rightarrow\bar{\Omega}^q)\simeq (\iota_\theta^*:\bEmb(X_p\times\R^d,\R^D)\rightarrow\bEmb(X_q\times\R^d,\R^D)). 
\] 
\end{enumerate}
 
\section{The Bousfield-Kan spectral sequence for spaces of embeddings modulo immersion}
Having set up the cosimplicial space $\bar{\Omega}$ computing $\bEmb(M,\R^D)$, we will now study its rational Bousfield-Kan spectral sequence. We first recall the definition of this spectral sequence and a criterion for convergence.

\subsection{The Bousfield-Kan spectral sequence in cohomology}
Let $Z$ be a cosimplicial space. We recall here the Bousfield-Kan spectral sequence in cohomology with rational coefficients aiming at computing $H^*(\text{Tot}(Z),\Q)$. Note that there are also versions for homology and homotopy groups but we leave that aside. For the remainder of the document, all coefficients are rational.

Applying the cochain functor to $Z$, we get a simplicial cochain complex

\[
\begin{tikzcd}
C^*(Z^0)\arrow[r] & C^*(Z^1)\arrow[l,shift right=1.5]\arrow[l,shift left=1.5]\arrow[r,shift left=1.5]\arrow[r,shift right=1.5] & C^*(Z^2)\cdots\arrow[l,shift left=3]\arrow[l]\arrow[l,shift right=3]
\end{tikzcd}.
\]

The Dold-Kan correspondence gives a double complex

\[
\begin{tikzcd}
C^*(Z^0) & C^*(Z^1)\arrow[l,"\partial"'] & C^*(Z^2)\arrow[l,"\partial"']\cdots
\end{tikzcd}.
\]

More explicitly, this is a second quadrant double complex with horizontal differential $\partial$ and vertical differential being the cochains differential.

\begin{center}
\begin{tikzcd}
& \vdots & \vdots & \vdots  \\
\cdots\arrow[r,"\partial"] & C^{2}(Z^2)\arrow[r,"\partial"]\arrow[u,"d"] & C^{2}(Z^1)\arrow[r,"\partial"]\arrow[u,"d"] & C^{2}(Z^0)\arrow[u,"d"] \\
\cdots\arrow[r,"\partial"] & C^{1}(Z^2)\arrow[u,"d"]\arrow[r,"\partial"] & C^{1}(Z^1)\arrow[u,"d"]\arrow[r,"\partial"] & C^{1}(Z^0)\arrow[u,"d"] \\
\cdots\arrow[r,"\partial"] & C^{0}(Z^2)\arrow[u,"d"]\arrow[r,"\partial"] & C^{0}(Z^1)\arrow[u,"d"]\arrow[r,"\partial"] & C^{0}(Z^0)\arrow[u,"d"]
\end{tikzcd}.
\end{center}

The Bousfield-Kan spectral sequence is nothing but the second quadrant spectral sequence induced by this double complex.

Its first page is 
\[
(E_1^{-p,q},\partial_1)=(H^q(Z^p),\partial:H^q(Z^p)\rightarrow H^q(Z^{p-1})).
\] 
The second page is then obtained by computing the horizontal differential: 
\[(E_2^{-p,q},\partial_2)=(H_p(H^q(Z)),\partial_2:E_2^{-p,q}\rightarrow E_2^{-p+2,q-1}).
\]
One of our goals will be to compute the second page for our model $\bar{\Omega}$.

In addition, we need a guarantee that this spectral sequence will converge towards $H^*(\text{Tot}(Z))$. For this, we will use the following criterion, which is a particular case of \cite{bousfield}[Theorem 3.4]. 

\begin{theorem}\label{convergence_condition}\cite[Theorem 2.11]{sinha}
Let $Z$ be a Reedy fibrant cosimplicial space such that
\begin{enumerate}
\item $Z$ is degreewise simply connected.
\item there exists $c>1$ such that $E^{-p,q}_2=0$ when $q< cp$ and $p,q\neq 0$.
\end{enumerate}
Then the associated Bousfiekd-Kan spectral sequence converges to $H^*(\text{Tot}(Z))$.
\end{theorem}

\subsection{The main result}

We assemble the material from the previous sections to compute the first two pages of the Bousfield-Kan spectral sequence of $\bar{\Omega}$. The main ingredients are the homotopy equivalences
\[
(\bar{\Omega}^\theta:\bar{\Omega}^p\rightarrow\bar{\Omega}^q)\simeq \lf(\iota_\theta^*:\bEmb(X_p\times\R^d,\R^D)\rightarrow\bEmb(X_q\times\R^d,\R^D)\ri)
\]
for all cosimplicial maps $\theta:[p]\rightarrow [q]$, the weak homotopy equivalences $\bEmb(X_p\times\R^d,\R^D)\simeq\Conf(X_p,\R^D)$ for $p\geq 0$ and an explicit description of the rational cohomology ring of configuration spaces.

\begin{proposition}\cite{cohen}
The cohomology ring $H^*(\Conf(n,\R^D);\Q)$ is isomorphic to the commutative graded algebra
\[
\frac{\operatorname{Sym}(\omega_{ij})_{1\leq i,j\leq n}}{(\omega_{ii},\omega^2_{ij},\omega_{ij}-(-1)^{D}\omega_{ji},\omega_{ij}\omega_{jl}+\omega_{jl}\omega_{li}+\omega_{li}\omega_{ij})}
\]
where each generator $\omega_{ij}$ is of degree $D-1$.
\end{proposition}

We will abbreviate the graded ring on the right $\mathcal{G}(n,D)$. Explicitly, for $i\neq j$, the generator $\omega_{ij}$ is obtained by pulling back the fundamental class in $H^*(S^{D-1})$ along the projection $\pi_{ij}:\Conf(k,\R^D)\rightarrow S^{D-1},(x_1,\cdots,x_k)\mapsto\frac{x_i-x_j}{\Norm{x_i-x_j}}$.

In particular, because of the weak homotopy equivalence (\cite{calculus})
\[
\ev:\bEmb(\underline{k}\times\R^d,\R^D)\xrightarrow{\simeq} \Conf(k,\R^D),
\]
we have an isomorphism on the cohomology rings and the class $\omega_{ij}\in H^*(\bEmb(\underline{k}\times\R^d,\R^D))$ is obtained by pulling back the fundamental class of $S^{D-1}$ along the map 
\[
(\eta,\gamma)\mapsto\frac{\eta_i(0)-\eta_j(0)}{\Norm{\eta_i(0)-\eta_j(0)}}
\]
where $\eta=(\eta_1,\cdots,\eta_k)$ is a tuple of embeddings $\eta_i:\{i\}\times\R^d\hookrightarrow\R^D$.

For the following proposition, recall that an element of $\bEmb(\underline{n}\times\R^d,\R^D)$ may be described as an embedding $\eta:\underline{n}\times\R^d\hookrightarrow\R^D$ and a path $\gamma:((D\eta_1)_{|0},\cdots,(D\eta_n)_{|0})\rightarrow (v,\cdots,v)$ in $V_d(D)^n$.

\begin{proposition}\label{map_cohomology}
Let $\eta\in\Emb^{fr}(\underline{k}\times\R^d,\underline{l}\times\R^d)$ whose underlying embedding $\underline{k}\times\R^d\hookrightarrow\underline{l}\times\R^d$ lies over the map $f:\underline{k}\rightarrow\underline{l}$. Then the induced morphism 
\[
H^*(\bEmb(\underline{k}\times\R^d,\R^D))\rightarrow H^*(\bEmb(\underline{l}\times\R^d,\R^D))
\]

sends the generator $\omega_{ij}$ to $\omega_{f(i)f(j)}$. 
\end{proposition}

In the following proof, all derivatives appearing are assumed to be evaluated at the origin.

\begin{proof}
Let $a:=\eta_i(0)\in\{f(i)\}\times\R^d,b:=\eta_j(0)\in\{f(j)\}\times\R^d$.

We distinguish two cases. First assume that $f(i)\neq f(j)$. We prove that the following diagram is homotopy commutative:
\[
\begin{tikzcd}
\bEmb(\underline{l}\times\R^d,\R^D)\arrow[dr,"\pi_{f(i)f(j)}"]\arrow[dd,"\eta^*"'] & \\
& S^{D-1} \\
\bEmb(\underline{k}\times\R^d,\R^D)\arrow[ur,"\pi_{ij}"'] &
\end{tikzcd}.
\]

On the one hand, given an embedding $(\mu,\gamma)\in\bEmb(\underline{l}\times\R^d,\R^D)$ we get that 
\[
(\pi_{ij}\circ \eta^*(\mu))=\frac{\mu_{f(i)}(a)-\mu_{f(j)}(b)}{\Norm{\mu_{f(i)}(a)-\mu_{f(j)}(b)}}.
\] 

On the other hand, we get that 
\[
\pi_{f(i)f(j)}(\mu)=\frac{\mu_{f(i)}(0)-\mu_{f(j)}(0)}{\Norm{\mu_{f(i)}(0)-\mu_{f(j)}(0)}}.
\]
A homotopy between these two maps is then given by

\begin{align*}
\bEmb(\underline{l}\times\R^d,\R^D)\times [0,1] & \rightarrow S^{D-1} \\
((\mu,\gamma),t) & \mapsto\frac{\mu_{f(i)}(ta)-\mu_{f(j)}(tb)}{\Norm{\mu_{f(i)}(ta)-\mu_{f(j)}(tb)}}
\end{align*}
which is well defined because the disks $\{f(i)\}\times\R^d,\{f(j)\}\times\R^d$ are disjoint. This implies that $H^*(\eta^*)(\omega_{ij})=\omega_{f(i)f(j)}$.

Now assume that $f(i)=f(j)=:p$. We prove that the assignment $(\mu,\gamma)\mapsto (\mu_p(a)-\mu_p(b))$ defines a map $\bEmb(\underline{l}\times\R^d,\R^D)\rightarrow V_1(D)$ which is nullhomotopic.

Let us first define $H:\bEmb(\underline{l}\times\R^d,\R^D)\times [0,1]\rightarrow V_1(D)$ by

\[
((\mu,\gamma),t)\mapsto
\left\{
\begin{array}{ll}
\frac{\mu_p((1-t)a)-\mu_p((1-t)b)}{1-t} & \text{if } t<1, \\
D\mu_p(a-b) & \text{otherwise}.
\end{array}
\right.
\] 
By definition of derivative and embedding, the map is indeed well defined and continuous. Next, the linear monomorphism $\R\rightarrow\R^d,1\mapsto(a-b)$ defines a restriction map $(a-b)^*:V_d(D)\rightarrow V_1(D)$. We also have a homotopy  
\[
G:\bEmb(\underline{l}\times\R^d,\R^D)\times [0,1]\rightarrow V_d(D)^l,((\mu,\gamma),t)\mapsto \gamma(t).
\]
Composing with the maps $V_d(D)^l\xrightarrow{\pi_p}V_d(D)\xrightarrow{(a-b)^*}V_1(D)$ provides a homotopy 
\[
H':\bEmb(\underline{l}\times\R^d,\R^D)\times [0,1]\rightarrow V_1(D)
\]
such that $H'((\mu,\gamma),0)=D\mu_p(a-b)$ and $H'((\mu,\gamma),1)=(a-b)^*(v)$, i.e $H'_{|t=1}$ is constant. Concatenating the homotopies $H,H'$ and composing with the projection $V_1(D)\rightarrow S^{D-1}$ provides the desired nullhomotopy $\pi_{ij}\circ\eta^*\simeq\cst_{(a-b)^*(v)}$. Therefore $H^*(\eta^*)(\omega_{ij})=0=\omega_{f(i)f(j)}$.

\end{proof}

We are now able to describe the first page of the Bousfield-Kan spectral sequence of the cosimplicial space $\bar{\Omega}$.

\begin{proposition}\label{E1_page}
The first page of the spectral sequence is given by

\[
E^{-p,*}_1\cong(\mathcal{G}(X_p,D),\partial_1)
\]
where $\partial_1:E^{-p,q}_1\rightarrow E^{-p+1,q}_1$ is defined on generators by

\[
\partial_1(\omega_{uv})=\displaystyle\sum\limits_{i=0}^{p}(-1)^i\omega_{d_i(u)d_i(v)}.
\]
\end{proposition}

\begin{proof}
Because of the weak homotopy equivalence

\[(\bar{\Omega}^q\xrightarrow{\bar{\Omega}^\theta}\bar{\Omega}^p)\simeq(\bEmb(X_q\times\R^d,\R^D)\xrightarrow{\iota_{\theta}^*}\bEmb(X_p\times\R^d,\R^D)),
\]
we get an isomorphism
\begin{align*}
& (H^*(\bar{\Omega}^p)\xrightarrow{H^*(\bar{\Omega}^\theta)}H^*(\bar{\Omega}^q)) \\
& \cong (H^*(\bEmb(X_p\times\R^d,\R^D))\xrightarrow{H^*(\iota_{\theta}^*)}H^*(\bEmb(X_q\times\R^d,\R^D))).
\end{align*}

Since $E_1^{-p,*}\cong H^*(\bar{\Omega}^p)$, this gives the isomorphism $E_1^{-p,\ast}\cong\mathcal{G}(X_p,D)$.

Moreover, for $0\leq i\leq p$, consider the face map $\partial^i:[p-1]\rightarrow [p]$. Then the differential $\partial_1$ is defined by 
\begin{align*}
\partial_1:E_1^{-p,*}\rightarrow E_1^{-p+1,*} \\
\partial_1=\displaystyle\sum_{i=0}^{p}(-1)^i H^*(\bar{\Omega}^{\partial^i}).
\end{align*}

By \Cref{map_cohomology}, this becomes under the previous isomorphism
\begin{align*}
\partial_1:\mathcal{G}(X_p,D)\rightarrow \mathcal{G}(X_{p-1},D) \\
\partial_1(\omega_{uv})=\displaystyle\sum\limits_{i=0}^{p}(-1)^i\omega_{d_i(u)d_i(v)}.
\end{align*}
\end{proof}

Note that $E^{-p,q}_1=0$ whenever $q$ is not a multiple of $D-1$.

Now fix $q\geq 0$ so that we get a chain complex $(E^{-,q}_1,d_1)$. For any $p>0$, consider the subspace $D^p\subset E^{-p,q}_1$ defined by
\[
D^p:=\displaystyle\sum_{i=0}^{p-1}\im(s_i)
\]
where $s_i$ is the degeneracy map sending a generator $\omega_{uv}$ to $\omega_{s_i(u)s_i(v)}$. We then get the normalized complex $NE^{-,q}_1$ defined by $NE^{-p,q}_1:=E^{-p,q}_1/D^p$ and the differential being induced from $d_1$ by the quotient map. This gives a quasi-isomorphism $(E^{-,q}_1,\partial_1)\xrightarrow{\sim}(NE^{-,q}_1,\partial_1)$.

\begin{lemma}\label{zero_normalized}
Let $k\geq 0$ be an integer. If $p>2dk$, then $NE^{-p,k(D-1)}_1= 0$.
\end{lemma}

\begin{proof}
We have a map of simplicial sets 
\[
\xi:X^{2k}\rightarrow E^{-,k(D-1)}_1,(u_1,v_1,\cdots,u_k,v_k)\mapsto\omega_{u_1v_1}\cdots\omega_{u_kv_k}.
\]

Because $M$ has dimension $d$ and $\norm{X}\cong M$, $X$ has no nondegenerate simplices above degree $d$. If $p>2dk$, we deduce that all $p$-simplices of $X^{2k}$ are degenerate hence so are their images. Therefore $\im(\xi)\subset D^p$. However $\im(\xi)$ spans $E^{-,k(D-1)}_1$ because each element is just a linear combination of products of $k$ generators. This implies that $E^{-p,k(D-1)}_1\subset D^p$ and thus $NE^{-p,k(D-1)}_1= 0$.
\end{proof}

\begin{corollary}\label{zero_E_2}
Let $k\geq 0$ be an integer. If $p>2dk$, then $E_2^{-p,k(D-1)}=0$.
\end{corollary}

\begin{proof}
By definition, $E_2^{-p,k(D-1)}=H_p(E^{-,k(D-1)}_1,\partial_1)$. Because of the quasi-isomorphism with the normalized complex, this is isomorphic to $H_p(NE^{-,k(D-1)}_1,\partial_1)$. By \Cref{zero_normalized}, $NE^{-p,k(D-1)}_1=0$ and thus so is $H_p(NE^{-,k(D-1)}_1,\partial_1)$.
\end{proof}

\begin{proposition}
If $D>2d+1$, the spectral sequence converges to $H^*(\bEmb(M,\R^D))$.
\end{proposition}

\begin{proof}
It is enough to check the conditions of \Cref{convergence_condition}. The first condition is met because of the weak homotopy equivalence $\bar{\Omega}^p\simeq \Conf(X_p,\R^D)$ and the latter is simply connected for $D>2$.

For the second condition, let $p,q\geq 0$ such that $q<\frac{(D-1)p}{2d}$ and $p\neq 0$. Write $q=k(D-1)$. If $k$ is not an integer, $E_1^{-p,q}=0$ so that $E_2^{-p,q}=0$. Otherwise, we have $p>2dk$ and by \Cref{zero_E_2}, $E_2^{-p,k(D-1)}=0$.
\end{proof}

Combining the results of this section, we get the following statement.

\begin{theorem}(\Cref{main_SS})
Let $M$ be a closed parallelizable manifold of dimension $d$, $X$ a finite simplicial set whose geometric realization is homeomorphic to $M$ and $D>2d+1$. Then there exists a second quadrant spectral sequence $\{(E^{-p,q}_r,\partial_r)_{p,q\geq 0}\}_{r\geq 0}$ converging to $H^*(\bEmb(M,\R^D),\Q)$ whose first page is given by

\[
E^{-p,\ast}_1=\lf(\mathcal{G}(X_p,D),\partial_1\ri)
\]
where $\partial_1:E^{-p,\ast}_1\rightarrow E^{-p+1,\ast}_1$ is defined on generators by

\[
\partial_1(\omega_{uv})=\displaystyle\sum\limits_{i=0}^{p}(-1)^i\omega_{d_i(u)d_i(v)}.
\]
\end{theorem}


\subsection{Computations for the circle}\label{computations}
In this section we assume $D\geq 5$ and odd.

We investigate in more detail the first page of the Bousfield-Kan spectral sequence for $M=S^1$. We first pick as simplicial model the simplicial set $X:=\Delta[1]/\partial\Delta[1]$. Explicitly, for $p\geq 0$, the set $X_p$ consists of ordered $(p+1)$-tuples $(0,\cdots,0,1,\cdots,1)$ where the constant tuples $(0,\cdots,0),(1,\cdots,1)$ are identified as an element $\ast$.  A nonconstant tuple $\sigma=(\sigma_0,\cdots,\sigma_p)$ is identified with an element of $\{1,\cdots,p\}$ by the assignment $\sigma\mapsto\sharp\{0\leq i\leq p,\sigma_i=0\}$. Using this identification, $X_p$ can be represented diagrammatically by the following figure. Faces are contractions of the corresponding arcs, identifying both endpoints while the degeneracy $s_i$ inserts a point in the middle of arc $d_i$.

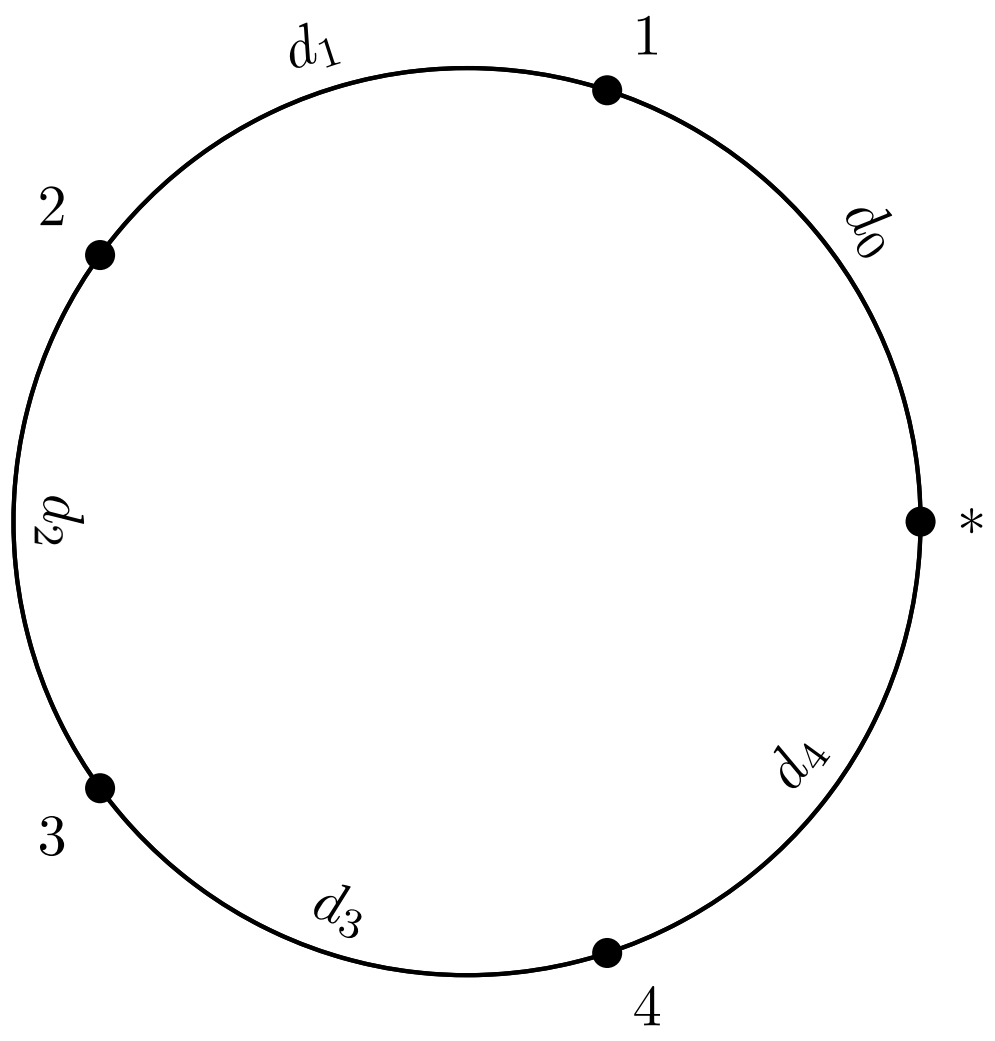
\begin{center}
\begin{tikzpicture}
    \def\r{3}

    \foreach \i/\label in {0/{\ast}, 72/{1}, 144/{2}, 216/{3}, 288/{4}} {
        \node[fill, circle, inner sep=2pt, label=\i:{$\label$}] (P\i) at (\i:\r) {};
    }

    \draw[thick] (0,0) circle (\r);

    \foreach \a/\b/\name in {0/72/d_0, 72/144/d_1, 144/216/d_2, 216/288/d_3, 288/360/d_4} {
        \draw[thick] (\a:\r) arc[start angle=\a, end angle=\b, radius=\r] 
        node[midway, above, sloped] {\(\name\)};
    }

\end{tikzpicture}
\end{center}

We can use this graphical description of $X$ to identify elements of $H^*(\Conf(X_p,\R^D))$ as chord diagrams on the circle. 

For example, the element $\omega_{12}\omega_{14}\omega_{23}$ is represented by

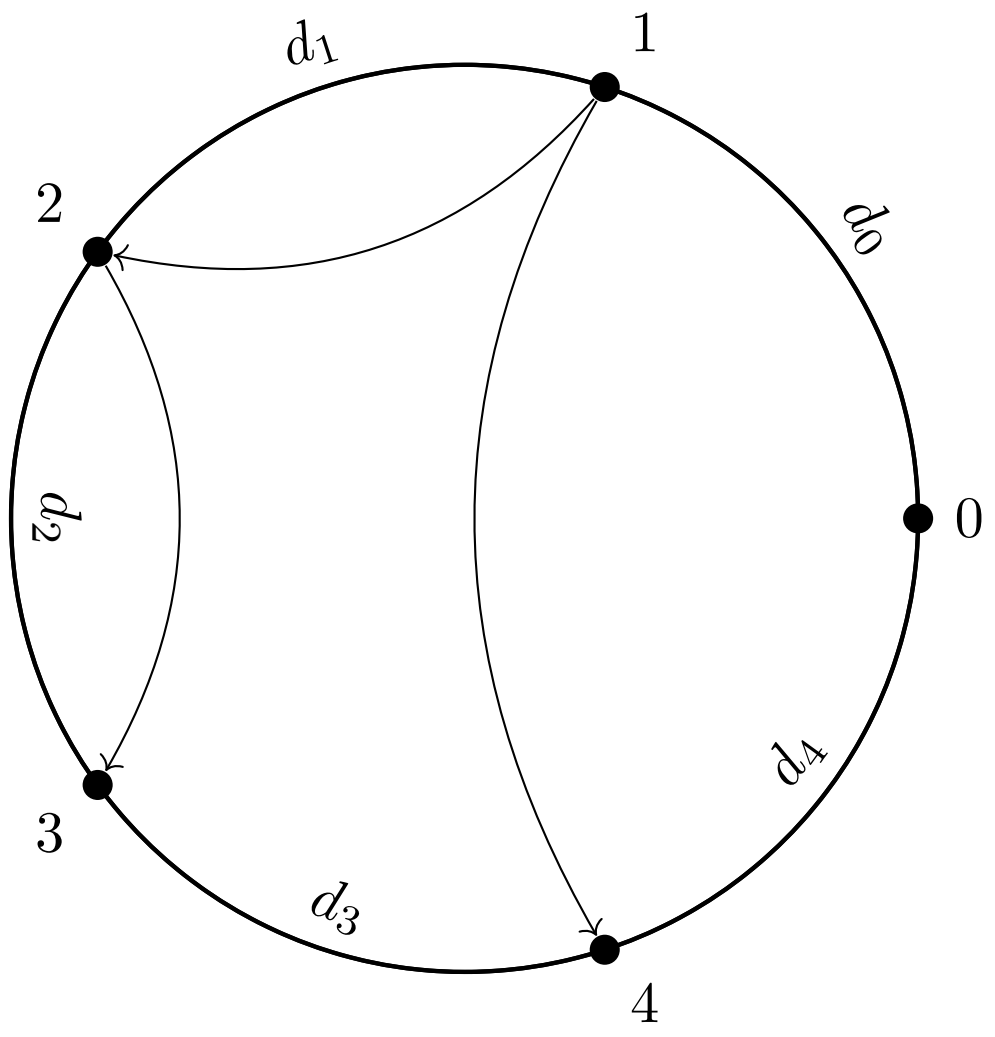
\begin{center}
\begin{tikzpicture}
    \def\r{3}

    \foreach \i/\label in {0/{0}, 72/{1}, 144/{2}, 216/{3}, 288/{4}} {
        \node[fill, circle, inner sep=2pt, label=\i:{$\label$}] (P\i) at (\i:\r) {};
    }

    \draw[thick] (0,0) circle (\r);

    \foreach \a/\b/\name in {0/72/d_0, 72/144/d_1, 144/216/d_2, 216/288/d_3, 288/360/d_4} {
        \draw[thick] (\a:\r) arc[start angle=\a, end angle=\b, radius=\r] 
        node[midway, above, sloped] {\(\name\)};
    }
    
    \draw[->, bend left] (P72) to (P144); 
    \draw[->, bend left] (P144) to (P216); 
    \draw[->, bend right] (P72) to (P288);

\end{tikzpicture}.
\end{center}

Note that because $D$ is odd, the generators commute i.e $\omega_{uv}\omega_{u'v'}=\omega_{u'v'}\omega_{uv}$, so that the ordering of the edges does not matter. However their orientations do.
Moreover the Arnold relations assert that there is no cycle in such a diagram.

\begin{lemma}\label{red_line}
Let $k\geq 0$ be an integer. If $p<k$, then $E^{-p,k(D-1)}_2=0$.
\end{lemma}

\begin{proof}
The case $k=0$ is obvious.
For $k>0$, it is enough to prove that $E^{-p,k(D-1)}_1=0$. By definition, $E^{-p,k(D-1)}\cong H^{k(D-1)}(\Conf(X_p,\R^D))\cong H^{k(D-1)}(\Conf(p+1,\R^D))$ which is zero for $k>p$.
\end{proof}

\Cref{zero_E_2} and \Cref{red_line} imply that the spectral sequence induced by the simplicial set $X$ is contained in the cone formed by the lines $q\equiv\frac{(D-1)p}{2},q\equiv (D-1)p$. Figure 1 illustrates the beginning of the spectral sequence related to $\bEmb(S^1,\R^5)$. Every unlabeled point is just zero. The code used to perform these computations can be found in \href{https://github.com/hayaro99/R.Haya-PhD-Coding-Projects/tree/main/BK_Spectral_Sequence_Computations}{\textcolor{blue}{this repository}}. We observe that the low-degree terms survive and in particular we get the first Betti numbers for $H^*(\bEmb(S^1,\R^5))$:

\begin{table}[h]
    \centering
    \begin{tabular}{c|cccccccccccc}
        \( q \) & 0 & 1 & 2 & 3 & 4 & 5 & 6 & 7 & 8 & 9 & 10 & 11 \\
        \hline
        \( \beta_q \) & 1 & 0 & 1 & 1 & 2 & 2 & 3 & 4 & 7 & 8 & 12 & 16
    \end{tabular}
    \caption{First Betti numbers}
\end{table}

Note that up to scaling the vertical axis, these computations remain identical for any $D\geq 5$ odd.

Finally, we mention the computations in \cite{tourtchine} related to Sinha's spectral sequence for long knots. Analogously to the cosimplicial space $\bar{\Omega}$, Sinha's model computes the space of long knots $\bEmb_\partial([0,1],[0,1]^D)$, using the standard simplex $\Delta[1]$ as a simplicial model for the interval $[0,1]$. In \cite{tourtchine}, Tourtchine thoroughly studies the associated Bousfield--Kan homology spectral sequence in both even and odd dimensions. Remarkably, in the odd-dimensional case, the first entries on the diagonal
\[
\bigl\{E^{-2k,k(D-1)}\bigr\}_{k\geq 0}
\]
of our spectral sequence agree with those on the corresponding diagonal of Sinha's spectral sequence \cite[Section B, Table 4]{tourtchine}.

\begin{figure}[H]
\centering
\resizebox{!}{0.95\textheight}{%
\begin{tikzpicture}
    \draw[->] (0,0) -- (-11,0) node[below] {\textbf{-p}};
    \draw[->] (0,0) -- (0,21) node[above] {\textbf{q}};

    \foreach \x in {-10,-9,...,0} {
        \draw (\x,0) -- (\x,-0.3) node[below] {\x};
    }

    \foreach \y in {0,2,...,20} {
        \draw (0,\y) -- (0.3,\y) node[right] {\y};
    }

    \foreach \x in {-10,-9,...,-1} {
        \draw[dotted, gray] (\x,0) -- (\x,20);
    }

    \foreach \y in {4,8,12,16,20} {
        \draw[dotted, gray] (0,\y) -- (-10,\y);
    }

    \draw[dotted, thick, blue] (0,0) -- (-10,20);

    \draw[dotted, thick, red] (0,0) -- (-5,20);

	\fill (0,0) circle (3pt);
    \node[above left] at (0,0) {\(\Q\)};    
    
    \fill (-1,4) circle (3pt);
    \node[above left] at (-1,4) {\(\Q\)};
    
    \fill (-2,4) circle (3pt);
    \node[above left] at (-2,4) {\(\Q\)};
    
    \fill (-3,8) circle (3pt);
    \node[above left] at (-3,8) {\(\Q^2\)};
    
    \fill (-4,8) circle (3pt);
    \node[above left] at (-4,8) {\(\Q^2\)};
    
    \fill (-4,12) circle (3pt);
    \node[above right] at (-4,12) {\(\Q\)};
    
    \fill (-5,12) circle (3pt);
    \node[above left] at (-5,12) {\(\Q^4\)};
    
    \fill (-6,12) circle (3pt);
    \node[above left] at (-6,12) {\(\Q^3\)};
    
    \fill (-6,16) circle (3pt);
    \node[above left] at (-6,16) {\(\Q^2\)};
    
    \fill (-7,16) circle (3pt);
    \node[above left] at (-7,16) {\(\Q^8\)};
    
    \fill (-8,16) circle (3pt);
    \node[above left] at (-8,16) {\(\Q^6\)};
    
    \fill (-8,20) circle (3pt);
    \node[above left] at (-8,20) {\(\Q^6\)};
    
    \fill (-9,20) circle (3pt);
    \node[above left] at (-9,20) {\(\Q^{16}\)};
    
    \fill (-10,20) circle (3pt);
    \node[above left] at (-10,20) {\(\Q^{10}\)};
    
    \draw[->] (-10,20) -- (-5,16) node[midway, above right] {\( d_D \)};
    \draw[->] (-8,16) -- (-3,12) node[midway, above right] {\( d_D \)};

\end{tikzpicture}
}
\caption{Figure 1: $E_D$-page of the spectral sequence for $D=5$}
\end{figure}
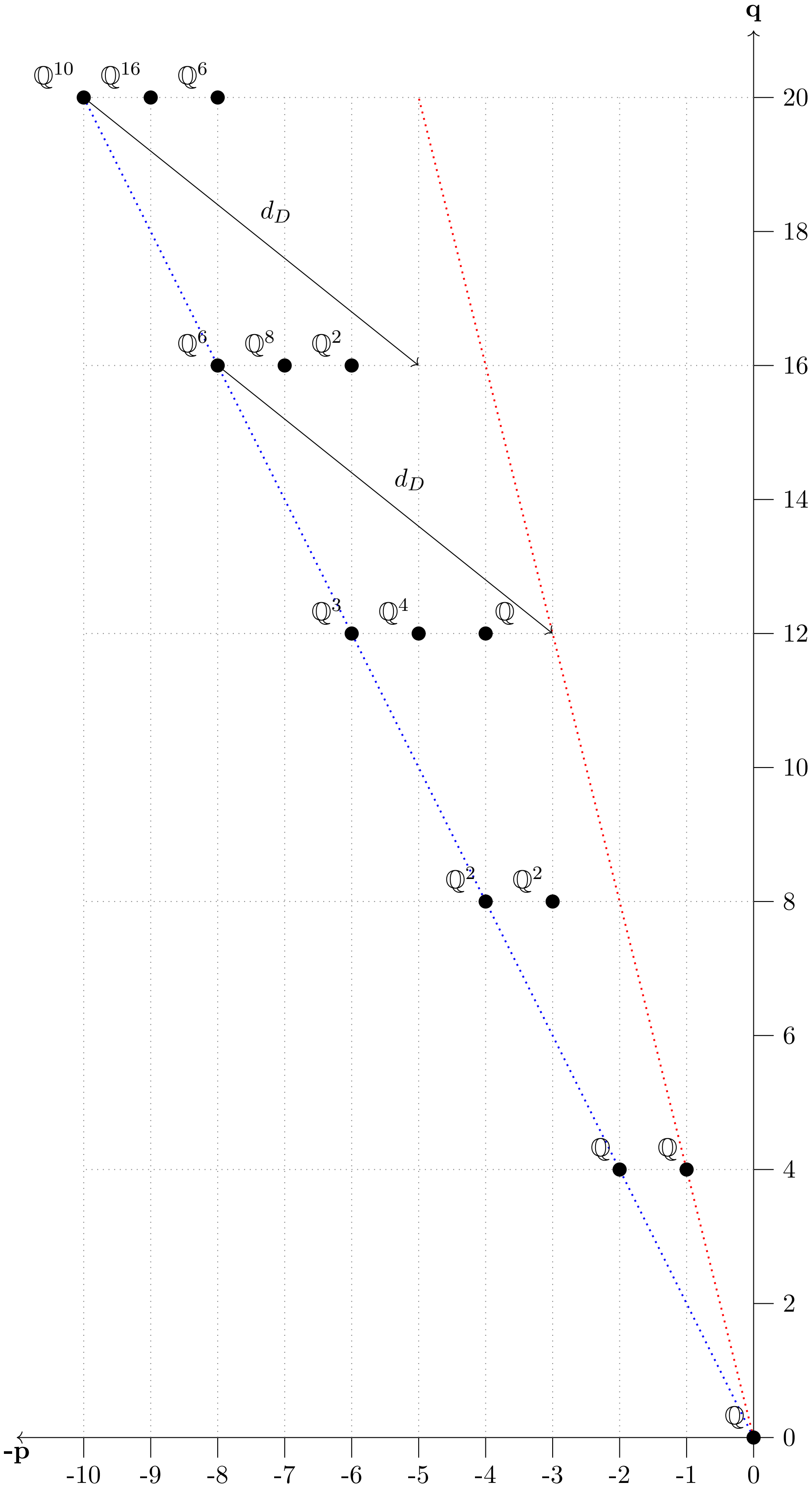

\section{The Bousfield-Kan spectral sequence for spaces of embeddings}
While restricting to spaces of embeddings modulo immersions allows simpler computations, it is still possible to get similar theoretical results for usual spaces of embeddings $\Emb(M,\R^D)$.  In \cite{sinha_bis}, for a smooth manifold with boundary of dimension at least $4$, Sinha already developed a similar model for the space of embeddings with a boundary condition $\Emb_\partial([0,1],W)$. Likewise, in \cite{moriya}, Moriya developed a similar model for the space of embeddings $\Emb(S^1,W)$ where $W$ is a smooth manifold of dimension at least $4$.

As before, we consider a closed $d$-dimensional smooth manifold $M$ with a framing and a finite simplicial set $X$ whose geometric realization is homeomorphic to $M$.

Consider the presheaf $\Emb(-,\R^D):\Man_d^{op}\rightarrow\Top$ and its Taylor approximation $T_\infty\Emb(-,\R^D)$. Again, we get a Reedy fibrant cosimplicial space whose totalization is weakly homotopy equivalent to $T_\infty\Emb(M,\R^D)$. If $D>d+2$, by the Goodwillie-Klein-Weiss excision estimate, this amounts to a Reedy fibrant cosimplicial space $\Omega$ satisfying  

\begin{enumerate}
\item $\Tot(\Omega)\simeq\Emb(M,\R^D)$. 
\item For each cosimplicial map $\theta:[p]\rightarrow [q]$, there is a framed embedding $\iota_\theta:X_q\times\R^d\hookrightarrow X_p\times\R^d$ such that $\pi_0(\iota_\theta)\cong (X_\theta:X_q\rightarrow X_p)$ and a weak homotopy equivalence of maps 
\[(\Omega^\theta:\Omega^p\rightarrow\Omega^q)\simeq (\iota_\theta^*:\Emb(X_p\times\R^d,\R^D)\rightarrow\Emb(X_q\times\R^d,\R^D)). 
\] 
\end{enumerate}

\begin{lemma}\label{homotopy_emb}
There is a homotopy equivalence $\Emb(\us{k}\times\R^d,\R^D)\xrightarrow{\simeq}\Conf(k,\R^D)\times V_d(D)^k$.
\end{lemma}

\begin{proof}
We first define a map $\Emb(\us{k}\times\R^d,\R^D)\rightarrow \Conf(k,\R^D)\times \Imm(\us{k}\times\R^d,\R^D),\eta=(\eta_1,\cdots,\eta_k)\mapsto((\eta_1(0),\cdots,\eta_k(0)),\eta)$. Composing with the homotopy equivalence $\Imm(\us{k}\times\R^d,\R^D)\xrightarrow{\simeq}V_d(D)^k$ provides the map $\Emb(\us{k}\times\R^d,\R^D)\rightarrow \Conf(k,\R^D)\times V_d(D)^k$. This map further fits into a ladder
\[
\begin{tikzcd}
\bEmb(\us{k}\times\R^d,\R^D)\arrow[r]\arrow[d] & \Emb(\us{k}\times\R^d,\R^D)\arrow[d]\arrow[r] & V_d(D)^k\arrow[d,equal] \\
\Conf(k,\R^D)\arrow[r,"\cst_v"'] & \Conf(k,\R^D)\times V_d(D)^k\arrow[r] & V_d(D)^k
\end{tikzcd}.
\]
Both left and right vertical arrows are weak homotopy equivalences. Thus so is the middle one by the five lemma.
\end{proof}

This allows an explicit description for the rational cohomology of $\Emb(\us{k}\times\R^d,\R^D)$. Indeed, we have the following formula for the rational cohomology ring of $V_d(D)$  (\cite[Theorem 3.14]{mimura}), where underscripts indicate the degree:

\begin{enumerate}
\item $\Lambda\lf(y_{D-d},x_{2(D-d)+3},x_{2(D-d)+7},\cdots,x_{2D-3}\ri)$ if $d,D$ are odd.
\item $\Lambda\lf(z_{D-1},x_{2(D-d)+1},x_{2(D-d)+5},\cdots,x_{2D-5}\ri)$ if $d$ is odd and $D$ even.
\item $\Lambda\lf(x_{2(D-d)+1},x_{2(D-d)+5},\cdots,x_{2D-3}\ri)$ if $d$ is even and $D$ is odd.
\item $\Lambda\lf(z_{D-1},y_{D-d},x_{2(D-d)+3},x_{2(D-d)+7},\cdots,x_{2D-5}\ri)$ if $d,D$ are even.
\end{enumerate}

In particular, we observe that $V_d(D)$ is $D-d-1$-connected.

\begin{lemma}
Let $p_d:V_d(D)\rightarrow S^{D-1}$ be the projection sending a frame $(v_1,\cdots,v_d)$ to $\frac{v_1}{\Norm{v_1}}$ and $\chi\in H^{D-1}(S^{D-1})$ the fundamental class. Then, up to a nonzero scalar:
\begin{enumerate}
\item $p_d^*(\chi)=y_{D-1}$ if $d=1$ and $D$ is odd.
\item $p_d^*(\chi)=0$ if $d\geq 2$ and $D$ is odd.
\item $p_d^*(\chi)=z_{D-1}$ if $D$ is even.
\end{enumerate}
\end{lemma}

\begin{proof}
Let us first treat the case of $D$ being odd. If $d=1$, $p$ is a homotopy equivalence thus induces an isomorphism $\Lambda(\chi)\xrightarrow{\cong}\Lambda(y_{D-1})$ whence the claim. Otherwise, for $d\geq 2$, the projection $p:V_d(D)\rightarrow S^{D-1}$ factors through the projection $V_d(D)\rightarrow V_2(D)$. But $H^{D-1}(V_2(D))=0$ so necessarily $p_d^*(\chi)=0$.

Now assume that $D$ is even. The proof is by induction on $d$ and by inspection of the proof of \cite[Theorem 3.14]{mimura}. Having settled the case $d=1$, assume $d>1$. The fiber sequence
\[
S^{D-d}\hookrightarrow V_d(D)\xrightarrow{q} V_{d-1}(D)
\]
induces the Gysin exact sequence

\[
\begin{tikzcd}
\cdots \arrow[r]
& H^i(V_{d-1}(D)) \arrow[r,"q^*"]
\arrow[d, phantom, ""{coordinate, name=Z}]
& H^i(V_d(D)) \arrow[dll,
rounded corners,
to path={ -- ([xshift=2ex]\tikztostart.east)
|- (Z) [near end]\tikztonodes
-| ([xshift=-2ex]\tikztotarget.west)
-- (\tikztotarget)}] \\
H^{i-(D-d)}(V_{d-1}(D)) \arrow[r,"\cup\theta"']
& H^{i+1}(V_{d-1}(D)) \arrow[r]
& \cdots
\end{tikzcd}
\]

where $\theta\in H^{D-d+1}(V_{d-1}(D))$ is the Euler class of $q$. In particular, taking $i=D-1$ yields the exact sequence

\[
\begin{tikzcd}
H^{d-2}(V_{d-1}(D)) \arrow[r,"\cup\theta"]
& H^{D-1}(V_{d-1}(D)) \arrow[r,"q^*"]
\arrow[d, phantom, ""{coordinate, name=Z}]
& H^{D-1}(V_d(D)) \arrow[dll,
rounded corners,
to path={ -- ([xshift=2ex]\tikztostart.east)
|- (Z) [near end]\tikztonodes
-| ([xshift=-2ex]\tikztotarget.west)
-- (\tikztotarget)}] \\
H^{d-1}(V_{d-1}(D)) \arrow[r,"\cup\theta"']
& H^{D}(V_{d-1}(D)).
& 
\end{tikzcd}
\]

If $d$ is even, the Euler class vanishes so that we get a short exact sequence
\[
0\rightarrow H^{D-1}(V_{d-1}(D))\xrightarrow{q^*}H^{D-1}(V_d(D))\rightarrow H^{d-1}(V_{d-1}(D))\rightarrow 0.
\]
Following the proof of \cite[Theorem 3.10]{mimura}, the generator $z_{D-1}\in H^{D-1}(V_d(D))$ is $q^*(z_{D-1})$. Because $p_d=p_{d-1}\circ q$, we get $z_{D-1}=q^*(p_{d-1}^*(\chi))=p_d^*(\chi)$.

If $d$ is odd, the same proof tells us that the projection $q':V_{d}(D)\rightarrow V_{d-2}(D)$ induces a monomorphism $(q')^*:H^*(V_{d-2}(D))\hookrightarrow H^*(V_d(D))$ mapping the generator $z_{D-1}\in H^{D-1}(V_{d-2}(D))$ to $z_{D-1}\in H^{D-1}(V_{d}(D))$. As for the case $d$ even, this implies, using the induction hypothesis, $z_{D-1}=p_d^*(\chi)$.
\end{proof}


Now that we have an exhaustive understanding of the \emph{objects} of the first page of the spectral sequence, it remains to understand the \emph{differentials}. This is the object of the following proposition, akin to \Cref{map_cohomology}. Using the isomorphism 
\[
H^*(\Emb(\underline{n}\times\R^d,\R^D))\cong H^*(\Conf(n,\R^D))\otimes H^*(V_d(D))^{\otimes n},
\]
given an element $\xi\in H^*(V_d(D))$, we will write $\xi^{(i)}$ for the element $1\otimes\cdots\otimes \underbrace{\xi}_{i\text{-th slot}}\otimes\cdots\otimes 1$.

\begin{proposition}\label{map_cohomology_bis}
Let
\[
\eta\in
\Emb^{\mathrm{fr}}(\underline{k}\times\R^d,
\underline{l}\times\R^d)
\]
be a framed embedding whose underlying map induces
$f:\underline{k}\rightarrow\underline{l}$ on connected components. Then the
induced morphism
\[
H^*(\eta^*):
H^*(\Emb(\underline{k}\times\R^d,\R^D))
\longrightarrow
H^*(\Emb(\underline{l}\times\R^d,\R^D))
\]
maps the generator $\omega_{ij}$ to
\begin{enumerate}
\item the generator $\omega_{f(i)f(j)}$ if $f(i)\neq f(j)$,
\item the generator $z_{D-1}^{(f(i))}$ if $f(i)=f(j)$, $d>1$
and $D$ is even,
\item $0$ if $f(i)=f(j)$, $d>1$ and $D$ is odd,
\item the generator $z_{D-1}^{(f(i))}$ if $f(i)=f(j)$, $d=1$
and $D$ is even,
\item $y_{D-1}^{(f(i))}$ if $f(i)=f(j)$, $d=1$, $D$ is odd and
$\eta_i(0)>\eta_j(0)$,
\item $-y_{D-1}^{(f(i))}$ if $f(i)=f(j)$, $d=1$, $D$ is odd and
$\eta_i(0)<\eta_j(0)$.
\end{enumerate}
Moreover, for any element $\xi\in H^*(V_d(D))$, the element $\xi^{(i)}$
is sent to $\xi^{(f(i))}$.
\end{proposition}

\begin{proof}
Let $i,j\in\underline{k}$ with $i\neq j$. If $f(i)\neq f(j)$, the same
argument as in the proof of \Cref{map_cohomology} shows that
\[
H^*(\eta^*)(\omega_{ij})=\omega_{f(i)f(j)}.
\]

Assume now that $f(i)=f(j)=:n$. Write
\[
\eta_i(0)=(n,a),\qquad \eta_j(0)=(n,b),
\]
with $a,b\in\R^d$. Since $\eta$ is an embedding, $a\neq b$. Define
\[
(a-b)^*:V_d(D)\longrightarrow S^{D-1}
\]
to be the map induced by the linear inclusion
\[
\R\longrightarrow\R^d,\qquad 1\longmapsto a-b.
\]
We claim that there is a homotopy commutative diagram
\[
\begin{tikzcd}
\Emb(\underline{l}\times\R^d,\R^D)
    \arrow[r,"\simeq"]
    \arrow[dd,"\eta^*"']
&
\Conf(l,\R^D)\times V_d(D)^l
    \arrow[d]
\\
&
V_d(D)\times\{n\}
    \arrow[d,"(a-b)^*"]
\\
\Emb(\underline{k}\times\R^d,\R^D)
    \arrow[r,"\pi_{ij}"']
&
S^{D-1}.
\end{tikzcd}
\]
Here the upper horizontal equivalence is the one induced by evaluation
and derivatives at the origins.

Let $\mu\in\Emb(\underline{l}\times\R^d,\R^D)$. On the one hand, the
upper-right composition maps $\mu$ to
\[
\frac{(D\mu_n)_{|0}(a-b)}
{\Norm{(D\mu_n)_{|0}(a-b)}}
\in S^{D-1}.
\]
On the other hand, the lower-left composition maps $\mu$ to
\[
\frac{\mu_n(a)-\mu_n(b)}
{\Norm{\mu_n(a)-\mu_n(b)}}.
\]
As in the proof of \Cref{map_cohomology}, the map
\begin{align*}
H:
\Emb(\underline{l}\times\R^d,\R^D)\times[0,1]
\rightarrow S^{D-1},
\\
(\mu,t)\mapsto
\lf\{
\begin{array}{ll}
\displaystyle
\frac{\mu_n(ta)-\mu_n(tb)}
{\Norm{\mu_n(ta)-\mu_n(tb)}} & t>0, \\[1.2em]
\displaystyle
\frac{(D\mu_n)_{|0}(a-b)}
{\Norm{(D\mu_n)_{|0}(a-b)}} & t=0
\end{array}
\ri.
\end{align*}
is well defined, continuous and defines a homotopy between the two
maps. In particular, they induce the same homomorphism on cohomology.

Suppose first that $d>1$. Any path from $e_1$ to $a-b$ in
$\R^d\setminus\{0\}$ defines a homotopy
\[
(a-b)^*\simeq p_d:V_d(D)\longrightarrow S^{D-1}.
\]
Hence the upper-right composition is homotopic to
\[
\Emb(\underline{l}\times\R^d,\R^D)
\xrightarrow{\simeq}
\Conf(l,\R^D)\times V_d(D)^l
\longrightarrow
V_d(D)\times\{n\}
\xrightarrow{p_d}
S^{D-1}.
\]
Taking cohomology and using the computation of $p_d^*(\chi)$, we obtain
\[
H^*(\eta^*)(\omega_{ij})
=
\begin{cases}
z_{D-1}^{(n)}, & D \text{ even},\\
0, & D \text{ odd}.
\end{cases}
\]

Suppose now that $d=1$. If $a-b>0$, then $(a-b)^*$ is homotopic to
$p_1$, whereas if $a-b<0$, it is homotopic to $-p_1$. Thus,
if $D$ is even, both cases give
\[
H^*(\eta^*)(\omega_{ij})=z_{D-1}^{(n)},
\]
since $(-1)^D=1$. If $D$ is odd, they give respectively
\[
H^*(\eta^*)(\omega_{ij})=y_{D-1}^{(n)}
\qquad\text{and}\qquad
H^*(\eta^*)(\omega_{ij})=-y_{D-1}^{(n)}.
\]
This proves the first part of the proposition.

Finally, we prove that for any element $\xi\in H^*(V_d(D))$, the element
$\xi^{(i)}$ is sent to $\xi^{(f(i))}$. We have a homotopy commutative
diagram
\[
\begin{tikzcd}
\Emb(\underline{l}\times\R^d,\R^D)
    \arrow[d,"\eta^*"']
    \arrow[r,"\simeq"]
&
\Conf(l,\R^D)\times V_d(D)^l
    \arrow[r]
&
V_d(D)^l
    \arrow[d,"f^*"]
\\
\Emb(\underline{k}\times\R^d,\R^D)
    \arrow[r,"\simeq"]
&
\Conf(k,\R^D)\times V_d(D)^k
    \arrow[r]
&
V_d(D)^k.
\end{tikzcd}
\]

Explicitly, the upper-right composition sends
$\mu\in\Emb(\underline{l}\times\R^d,\R^D)$ to
\[
\lf((D\mu_{f(j)})_{|0}\ri)_{j\in\underline{k}}
\in V_d(D)^k,
\]
whereas the lower-left composition sends $\mu$ to
\[
\lf(
(D\mu_{f(j)})_{|\eta_j(0)}
\circ(D\eta_j)_{|0}
\ri)_{j\in\underline{k}}.
\]

Since $\eta$ is a framed embedding, its framing determines, for each
$j\in\underline{k}$, a path
\[
\gamma_j:[0,1]\rightarrow\Gl(d)
\]
from $(D\eta_j)_{|0}$ to the identity. Therefore
\[
(\mu,t)\mapsto
\lf(
(D\mu_{f(j)})_{|\eta_j(0)}
\circ\gamma_j(t)
\ri)_{j\in\underline{k}}
\]
defines a homotopy from the lower-left composition to the map
\[
\mu\mapsto
\lf(
(D\mu_{f(j)})_{|\eta_j(0)}
\ri)_{j\in\underline{k}}.
\]
The latter is in turn homotopic to the upper-right composition through
\[
\Emb(\underline{l}\times\R^d,\R^D)\times[0,1]
\rightarrow V_d(D)^k,
\qquad
(\mu,t)\mapsto
\lf(
(D\mu_{f(j)})_{|(1-t)\eta_j(0)}
\ri)_{j\in\underline{k}}.
\]
Thus the diagram is homotopy commutative, and we deduce that
$\xi^{(i)}$ is sent to $\xi^{(f(i))}$.
\end{proof}

Knowing the objects and the differentials, we get an explicit description for the first page of the spectral sequence.

Now fix $q\geq 0$ so that we get a chain complex $(E^{-,q}_1,\partial_1)$. As before, for any $p>0$, consider the subspace $D^p\subset E^{-p,q}_1$ defined by
\[
D^p:=\displaystyle\sum_{i=0}^{p-1}\im(s_i)
\]
where $s_i$ is the degeneracy map sending a generator $\omega_{uv}$ to $\omega_{s_i(u)s_i(v)}$. We then get the normalized complex $NE^{-,q}_1$ defined by $NE^{-p,q}_1:=E^{-p,q}_1/D^p$ and the differential being induced from $\partial_1$ by the quotient map. This gives a quasi-isomorphism $(E^{-,q}_1,\partial_1)\xrightarrow{\sim}(NE^{-,q}_1,\partial_1)$.

\begin{lemma}\label{zero_normalized_bis}
Let $p,q\geq 0$ be integers. If $2d+1<D$ and $2dq<(D-1)p$, then $NE^{-p,q}_1= 0$.
\end{lemma}

\begin{proof}

By \Cref{map_cohomology_bis}, forgetting the algebra structure, for a fixed $q\geq 0$ we get a simplicial vector space $E^{-\bullet,q}_1$ with faces and degeneracies defined on generators by \Cref{map_cohomology_bis}. Since any degeneracy map $s_i:X_{p-1}\rightarrow X_p$ is injective, its induced map $E^{-p+1,q}_1\rightarrow E^{-p,q}_1$ is obtained on generators by

\begin{align*}
\omega_{uv} &\mapsto\omega_{s_i(u)s_i(v)}, \\
\xi^{(u)} &\mapsto \xi^{s_i(u)}.
\end{align*}

Now recall that $H^*(\Omega^p)\cong H^*(\Conf(X_p,\R^D))\otimes H^*(V_d(D))^{\otimes X_p}$ and fix an element $\alpha\in H^q(\Omega^p)$ written as 
\[
\alpha:=\omega_{u_1v_1}\cdots\omega_{u_kv_k}\otimes\bigotimes\limits_{\sigma\in X_p}\xi_{\sigma}.
\]

In particular $q=k(D-1)+\sum_{\sigma\in X_p}\deg(\xi_{\sigma})$. Let $l\geq 0$ be the number of elements $\xi_{\sigma}$ such that $\deg(\xi_{\sigma})>0$ and write $\sigma_1,\cdots,\sigma_l$ the indices for which $\deg(\xi_{\sigma_i})>0$. Since $V_d(D)$ is $(D-d-1)$-connected, we deduce that
\[
q=k(D-1)+\sum_{\sigma\in X_p}\deg(\xi_{\sigma})\geq k(D-1)+l(D-d).
\]
Moreover, since $D>2d+1$ so that $D-d>\frac{D-1}{2}$, this further yields
\[
q\geq \lf(k+\frac{l}{2}\ri)(D-1).
\]
By assumption, we have $(D-1)p>2dq$ so that 
\[
p>d(2k+l).
\]
Since $\alpha\in H^q(\Omega^p)$, the $2k+l$ indices $u_1,v_1,\cdots,u_k,v_k,\sigma_1,\cdots,\sigma_l$ all belong to $X_p$. However, since $p>(2k+l)d$ and $X$ has dimension $d$, necessarily there exists a degeneracy map $s:X_{p-1}\rightarrow X_p$ such that $u_1,v_1,\cdots,u_k,v_k,\sigma_1,\cdots,\sigma_l\in s(X_{p-1})$. This implies that $\alpha\in s(H^q(\Omega^{p-1}))$.

Because $H^q(\Omega^p)$ is generated as a vector space by elements of the form 

\[
\alpha:=\omega_{u_1v_1}\cdots\omega_{u_kv_k}\otimes\bigotimes\limits_{\sigma\in X_p}\xi_{\sigma}
\]

and any such element is in the image of a degeneracy map, we deduce that $NE^{-p,q}_1=0$.
\end{proof}

\begin{corollary}\label{zero_E_2_bis}
Let $k\geq 0$ be an integer. If $2dq<(D-1)p$, then $E_2^{-p,q}=0$.
\end{corollary}

\begin{proof}
By definition, $E_2^{-p,q}=H_p(E^{-,q}_1,\partial_1)$. Because of the quasi-isomorphism with the normalized complex, this is isomorphic to $H_p(NE^{-,q}_1,\partial_1)$. By \Cref{zero_normalized_bis}, $NE^{-p,q}_1=0$ and thus so is $H_p(NE^{-,q}_1,\partial_1)$.
\end{proof}

\begin{proposition}
If $D>2d+1$, the spectral sequence converges to $H^*(\Emb(M,\R^D))$.
\end{proposition}

\begin{proof}
It is enough to check the conditions of \Cref{convergence_condition}. The first condition is met because of the weak homotopy equivalence $\Omega^p\simeq \Conf(X_p,\R^D)\times V_d(D)^{X_p}$ and the latter is simply connected for $D>d+2$.

For the second condition, take $c=\frac{D-1}{2d}>1$. By \Cref{zero_E_2_bis}, $E^{-p,q}_2=0$ when $q<cp$ and $p\neq 0$ so that the second condition is also met. 
\end{proof}

Combining the results of this section, we get the following statement.

\begin{theorem}(\Cref{main_SS_bis})
Let $M$ be a closed parallelizable manifold of dimension $d$, $X$ a finite simplicial set whose geometric realization is homeomorphic to $M$ and $D>2d+1$. Then there exists a second quadrant spectral sequence $\{(E^{-p,q}_r,\partial_r)_{p,q\geq 0}\}_{r\geq 0}$ converging to $H^*(\Emb(M,\R^D),\Q)$. Moreover its first page is given by
\begin{enumerate}
\item $E^{-p,\ast}_1\cong \mathcal{G}(X_p,D)\otimes H^*(V_d(D))^{\otimes X_p}$.
\item The differential $\partial_1:E^{-p,\ast}_1\rightarrow E^{-(p-1),\ast}_1$ is defined by $\partial_1=\sum_{i=0}^p (-1)^i d_i$ where 
\[
d_i:H^*(\Omega^p)\rightarrow H^*(\Omega^{p-1})
\]
is induced from a framed embedding $X_p\times\R^d\hookrightarrow X_{p-1}\times\R^d$ over the face map $d_i:X_p\rightarrow X_{p-1}$, as in \Cref{map_cohomology_bis}.
\end{enumerate}

\end{theorem}

\bibliographystyle{alpha}
\bibliography{bibliography_thesis}

\bigskip
\noindent

\textit{Email address:}
\href{mailto:rodrigue.haya@uclouvain.be}{\texttt{rodrigue.haya@uclouvain.be}}\\
\textsc{Institut de Recherche en Mathématique et Physique,
Université catholique de Louvain, chemin du cyclotron 2 bte L7.01.02, B–1348 Louvain-la-Neuve, Belgium}

\end{document}